\documentclass[11pt,a4paper]{amsart}
\usepackage{iftex}
\ifPDFTeX
  \usepackage[utf8]{inputenc}
  \usepackage[T1]{fontenc}
  \IfFileExists{lmodern.sty}{\usepackage{lmodern}}{}
  \usepackage[english]{babel}
\else
  \usepackage{fontspec}
  \usepackage{polyglossia}
  \setdefaultlanguage{english}
\fi
\usepackage{amsmath,amssymb,amsthm,mathtools}
\usepackage[margin=2.5cm]{geometry}
\usepackage{enumitem}
\usepackage{booktabs}
\usepackage[hidelinks]{hyperref}
\setlist{itemsep=2pt,topsep=3pt}
\makeatletter
\renewcommand\section{\@startsection{section}{1}{\z@}%
  {-3.5ex \@plus -1ex \@minus -.2ex}%
  {2.3ex \@plus.2ex}%
  {\normalfont\Large\bfseries\centering}}
\renewcommand\subsection{\@startsection{subsection}{2}{\z@}%
  {-3.25ex\@plus -1ex \@minus -.2ex}%
  {1.5ex \@plus .2ex}%
  {\normalfont\large\bfseries\centering}}
\makeatother

\newcommand{\Q}{\mathbb{Q}}
\newcommand{\Z}{\mathbb{Z}}
\newcommand{\R}{\mathbb{R}}
\newcommand{\C}{\mathbb{C}}
\newcommand{\F}{\mathbb{F}}
\newcommand{\PP}{\mathbb{P}}
\newcommand{\OK}{\mathcal{O}_K}
\newcommand{\Kinf}{K_\infty}
\newcommand{\Fc}{\mathcal{F}}
\newcommand{\p}{\mathfrak{p}}
\newcommand{\q}{\mathfrak{q}}
\newcommand{\dd}{\mathfrak{d}}
\newcommand{\Hc}{\mathcal{H}}
\newcommand{\abs}[1]{\lvert #1\rvert}
\newcommand{\nrm}[1]{\lVert #1\rVert}
\newcommand{\sz}[1]{\lvert #1\rvert_\infty}
\newcommand{\st}{(\star)}
\DeclareMathOperator{\disc}{disc}
\DeclareMathOperator{\vol}{vol}
\DeclareMathOperator{\covol}{covol}
\DeclareMathOperator{\SL}{SL}
\DeclareMathOperator{\GL}{GL}

\theoremstyle{plain}
\newtheorem{theorem}{Theorem}[section]
\newtheorem{proposition}[theorem]{Proposition}
\newtheorem{lemma}[theorem]{Lemma}
\newtheorem{corollary}[theorem]{Corollary}
\newtheorem{conjecture}[theorem]{Conjecture}
\newtheorem{mainthm}{Theorem}

\newtheorem{maincor}[mainthm]{Corollary}
\theoremstyle{remark}
\newtheorem{remark}[theorem]{Remark}

\title[Thue equations:  failures of the
integral Hasse principle and the $100\%$ conjecture ]{Thue equations over $\Q$ and imaginary quadratic fields:\\ small solutions, failures of the
integral Hasse principle\\ and the $100\%$ conjecture on average}
\author[B. Faye]{Bernadette Faye}
\date{}
\begin{document}
\maketitle

\begin{abstract}
Let $K$ be $\Q$ or an imaginary quadratic field of class number one, let $n\geq3$, and let $h$ be a
non-zero integer of~$K$. We show that almost all binary forms~$F$ of degree~$n$ with coefficients in the
ring of integers of~$K$ and height at most~$X$ do not represent~$h$ by a solution of size at most
$X^n/(\log X)^n$. Combined with the quantitative subspace theorem, this shows that a positive proportion of
the Thue equations $F(x,y)=h$ are soluble everywhere locally but not in integers. For $K=\Q$ this gives a
new proof of a theorem of Akhtari and Bhargava. We also show that, on average over~$h$, $100\%$ of the
everywhere locally soluble equations have no integral solution.
\end{abstract}


\section{Introduction}

\subsection{Thue equations and the integral Hasse principle}
Let
\[F(x,y)=a_0x^n+a_1x^{n-1}y+\dots+a_ny^n\]
be a binary form of degree $n\geq3$ with integer coefficients and non-zero discriminant, and let $h$ be a
non-zero integer. Thue~\cite{Th09} proved that the equation
\begin{equation}\label{eq:thue}
F(x,y)=h
\end{equation}
has only finitely many solutions in~$\Z^2$, and Baker~\cite{Ba68} made this result effective. Later, many
authors bounded the number of solutions independently of the coefficients of~$F$; see, for instance, the
article of Bombieri and Schmidt~\cite{BS87}.

In the spirit of arithmetic statistics, one may fix~$h$, let $F$ vary, and ask how often
equation~\eqref{eq:thue} is soluble. We order the forms by their height, that is, by the largest absolute
value of their coefficients. Akhtari and Bhargava~\cite{AB19} proved that a positive proportion of the
equations~\eqref{eq:thue} are soluble in~$\R$ and in~$\Z_p$ for every prime~$p$, but not in~$\Z$. This
remains true if one requires moreover the form~$F$ to be maximal. They also proved the same result for the
$\GL_2(\Z)$-classes of cubic forms ordered by discriminant.

Several related results followed. Akhtari~\cite{Ak22} treated quartic forms ordered by their invariants.
Bengoechea~\cite{Be22} produced forms that fail the integral Hasse principle simultaneously for all~$h$ in a
range. Alpöge, Bhargava and Shnidman~\cite{ABS25} proved a related statement on the monogenicity of cubic
fields.

Akhtari and Bhargava also recall the following conjecture~\cite[\S1]{AB19}: for every $n\geq3$,
$100\%$ of the forms that locally represent a fixed integer~$h$ do not represent it globally. Dietmann and
Marmon~\cite{DM15} proved the analogous statement for the binomial forms $ax^n+by^n$, assuming the abc
conjecture. A proof of the conjecture has been announced in~\cite{Ma25}; see Remark~\ref{rem:marques}
below.

According to Akhtari and Bhargava, their method should likely apply over number fields. For this, one
needs extensions to number fields of the results on Thue equations that they use. Among these results is
the bound of Akhtari~\cite{Ak15} for the number of solutions of $F(x,y)=m$ when $m$ is small compared with
the discriminant of~$F$. The constructions of Akhtari and Bhargava, like those of Bombieri and
Schmidt~\cite{BS87}, hold without essential change over any number field~\cite[\S1]{AB19}. We are not
aware of an extension of~\cite{Ak15} to number fields, and our proof of Theorem~\ref{thm:D} below does
not need it.

The objective of this article is to study these questions over~$\Q$ and over the imaginary quadratic
fields simultaneously. These are exactly the number fields with finitely many units. Equivalently, they are
the number fields with only one archimedean place, and their ring of integers is discrete in the
completion at this place. All our arguments apply to both cases at once.

Over~$\Q$, we obtain new information on the conjecture (Theorems~\ref{thm:A}, \ref{thm:B}
and~\ref{thm:E}, and Corollary~\ref{cor:F}) and a new proof of the theorem of Akhtari and Bhargava. Over
the imaginary quadratic fields, our results are, to our knowledge, the first of this kind.

\subsection{Setting}
Everywhere below, $K$ is either~$\Q$ or an imaginary quadratic field, and $d=[K:\Q]$. We fix an embedding
$K\subset\C$, and we denote by~$\Kinf$ the closure of~$K$ in~$\C$. Thus $\Kinf=\R$ if $d=1$, and
$\Kinf=\C$ if $d=2$. We denote by $\abs\cdot$ the usual absolute value.

We denote by~$\OK$ the ring of integers of~$K$, by~$h_K$ its class number and by~$w_K$ the number of units
of~$\OK$; recall that $w_K\in\{2,4,6\}$. For $z\in K$ we set $N(z)=\abs z^d$, so that
$N(z)=\abs{N_{K/\Q}(z)}$.

For $X>0$ we set
\[D(X)=\{z\in\Kinf:\ \abs z\leq X\},\qquad N_K(X)=\#\bigl(\OK\cap D(X)\bigr),\]
and $D=D(1)$. We denote by~$V_K$ the volume of~$D$ for the Lebesgue measure on $\Kinf=\R$ or~$\R^2$; thus
$V_K=2$ if $d=1$, and $V_K=\pi$ if $d=2$. We denote by $\covol(\OK)$ the covolume of the lattice~$\OK$
in~$\Kinf$. We have $\covol(\Z)=1$, and $\covol(\OK)=\sqrt{\abs{d_K}}/2$ if $K$ is imaginary quadratic of
discriminant~$d_K$. Then
\begin{equation}\label{eq:NK}
\frac{N_K(X)}{X^d}\longrightarrow\frac{V_K}{\covol(\OK)}\qquad\text{as }X\to\infty.
\end{equation}

The height of a binary form
\[F(x,y)=\sum_{i=0}^na_ix^{n-i}y^i\in\OK[x,y]\]
is $H(F)=\max_i\abs{a_i}$. We denote by $\Fc_n(X)$ the set of forms of degree~$n$ and height at
most~$X$. Thus $\#\Fc_n(X)=N_K(X)^{n+1}$.

For $x=(x_1,x_2)\in\C^2$ we set
\[\sz x=\max\bigl(\abs{x_1},\abs{x_2}\bigr),\qquad\nrm x=\bigl(\abs{x_1}^2+\abs{x_2}^2\bigr)^{1/2},\]
and we call $\sz x$ the size of~$x$. We use the same notation $\nrm\cdot$ for the Euclidean norm
on~$\C^m$ for every~$m$.

Finally, for $h\in\OK\setminus\{0\}$ and $X,Y\geq1$ we set
\begin{align*}
N_h(X)&=\#\{F\in\Fc_n(X):\ F(x)=h\text{ for some }x\in\OK^2\},\\
N_h(X;Y)&=\#\{F\in\Fc_n(X):\ F(x)=h\text{ for some }x\in\OK^2\text{ with }\sz x\leq Y\},\\
L_h(X)&=\#\{F\in\Fc_n(X):\ F(x)=h\text{ is soluble in }\Kinf^2\text{ and in }\mathcal O_\p^2\text{ for
every prime }\p\}.
\end{align*}
Note that the archimedean condition in the definition of $L_h(X)$ is empty unless $K=\Q$ and $n$ is even.
We show in Proposition~\ref{prop:family} that the limit
\[\rho_K(h)=\lim_{X\to\infty}\frac{L_h(X)}{\#\Fc_n(X)}\]
exists and is positive; it is a product of local densities. Hence the folk conjecture, and its analogue
over the imaginary quadratic fields, can be stated as follows.

\begin{conjecture}[the $100\%$ conjecture over $K$]\label{conj:100}
Let $n\geq3$ and $h\in\OK\setminus\{0\}$. Then $N_h(X)/\#\Fc_n(X)\to0$ as $X\to\infty$. Equivalently,
$100\%$ of the forms~$F$ for which $F(x,y)=h$ is everywhere locally soluble are such that $F(x,y)=h$ has no
solution in~$\OK^2$.
\end{conjecture}

Most of our results need the following assumption:
\[\st\qquad h_K=1,\quad\text{or}\quad h\in\OK^\times.\]
It allows us to write every solution of $F(x,y)=h$ as a multiple of a primitive solution
(Lemma~\ref{lem:decomp}). Under~$\st$, we denote by~$\tau_n(h)$ the number of ideals~$\dd$ of~$\OK$ such
that $\dd^n$ divides $h\OK$, and we set
\[e_n=\#\{\zeta\in\OK^\times:\ \zeta^n=1\}.\]
For $K=\Q$ the assumption~$\st$ always holds, $\tau_n(h)$ is the number of positive integers~$g$ such that
$g^n\mid h$, and $e_n$ is equal to $1$ or~$2$ according as $n$ is odd or even.

\subsection{Results}
Here are our principal results. The first one says that the solutions of size up to almost~$X^n$ are
rare.

\begin{mainthm}\label{thm:A}
Assume $\st$ and $n\geq3$. There are constants $c_1,c_2,c_3>0$, depending only on $n$, $K$ and~$h$, such
that for all $X,Y\geq1$
\[N_h(X;Y)\leq\tau_n(h)\Bigl(c_1X^{dn}+c_2+c_3X^dY^d(1+d\log Y)^{n-1}\Bigr).\]
In particular, if $Y=Y(X)\geq1$ satisfies $Y^d(1+\log Y)^{n-1}/X^{dn}\to0$ as $X\to\infty$, then
$N_h(X;Y)/\#\Fc_n(X)\to0$ as $X\to\infty$. This holds, for instance, for $Y=X^n/(\log X)^n$.
\end{mainthm}

The constants $c_1$, $c_2$ and~$c_3$ are given explicitly in~\eqref{eq:constants}. For
$Y=X^n/(\log X)^n$ and $X\geq e$, we show in Section~\ref{sec:A} that
\[\frac{N_h(X;Y)}{\#\Fc_n(X)}\leq\frac C{(\log X)^{dn-n+1}},\]
where $C$ depends only on $n$, $K$ and~$h$. Note that the term $c_1X^{dn}$ has the right order of
magnitude: if $X\geq\abs h$, the $N_K(X)^n$ forms with $a_0=h$ represent~$h$ at the point $(1,0)$.

Our second result is an asymptotic formula for the number of forms that represent~$h$ by a solution which
is not too large. We say that a pair $u\in\OK^2$ is primitive if $u_1\OK+u_2\OK=\OK$. For a primitive
pair~$u$ we set
\[w(u)=(u_1^n,u_1^{n-1}u_2,\dots,u_2^n),\qquad
W_u=\Bigl\{t\in\Kinf^{n+1}:\ \sum_{i=0}^nt_iw_i(u)=0\Bigr\},\]
and
\[\nu_K(u)=\frac{\vol_{dn}\bigl(D^{n+1}\cap W_u\bigr)}{\covol(\OK)^n\,\nrm{w(u)}^d},\qquad
\kappa_{n,K}=\sum_{u}\nu_K(u),\]
where the sum runs over all primitive pairs. There is an equivalent expression of~$\nu_K(u)$. Let
$U_0,\dots,U_n$ be independent random variables, uniformly distributed on~$D$, and let $\varphi_u$ be the
density of the random variable $\sum_iw_i(u)U_i$. Then
\[\nu_K(u)=\frac{V_K^{n+1}\varphi_u(0)}{\covol(\OK)^n}.\]
For $K=\Q$, the number $\nu_\Q(u)$ is the volume of a central hyperplane section of the cube
$[-1,1]^{n+1}$, divided by $\nrm{w(u)}$.

\begin{mainthm}\label{thm:B}
Assume $\st$ and $n\geq3$. The series $\kappa_{n,K}$ converges. Let $Y=Y(X)\geq1$ be such that $Y\to\infty$
and $Y^d(1+\log Y)^{n-1}/X^{d(n-1)}\to0$ as $X\to\infty$. Then, as $X\to\infty$,
\begin{gather*}
X^{-dn}\sum_{F\in\Fc_n(X)}\#\{x\in\OK^2:\ \sz x\leq Y,\ F(x)=h\}\longrightarrow\tau_n(h)\,\kappa_{n,K},\\
X^{-dn}\,N_h(X;Y)\longrightarrow e_n^{-1}\,\tau_n(h)\,\kappa_{n,K}.
\end{gather*}
\end{mainthm}

By~\eqref{eq:NK}, the second limit can be written in terms of the proportion of forms of height at
most~$X$ that represent~$h$ by a solution of size at most~$Y$:
\[X^d\,\frac{N_h(X;Y)}{\#\Fc_n(X)}\longrightarrow\frac{\tau_n(h)\,C_{n,K}}{e_n}\qquad(X\to\infty),
\qquad\text{where}\quad C_{n,K}=\covol(\OK)\sum_u\varphi_u(0),\]
the sum running over the primitive pairs. For cubic forms we computed these constants numerically in
Section~\ref{sec:constants}; we find, for instance, $C_{3,\Q}=4.7675$ and $C_{3,\Q(i)}=7.1496$
(Table~\ref{tab:CK}).

Large solutions are treated with the quantitative subspace theorem.

\begin{mainthm}\label{thm:C}
For every $n\geq3$ there is a constant $c_4(n)$ such that the following holds for $K=\Q$ and for every
imaginary quadratic field~$K$. For every $H_0\geq1$ there is $X_0=X_0(n,H_0)$ such that, for $X\geq X_0$
and every $F\in\Fc_n(X)$ with $\disc F\neq0$, the points $x\in\OK^2$ with $0<\abs{F(x)}\leq H_0$ and
$\nrm x\geq X^{n-1/2}$ lie on at most $c_4(n)$ lines through the origin. Consequently there are at most
$c_4(n)(2H_0^{1/n}+1)^d$ such points, and for every $m\in\OK$ with $0<\abs m\leq H_0$ the equation
$F(x)=m$ has at most $n\,c_4(n)$ solutions $x\in\OK^2$ with $\nrm x\geq X^{n-1/2}$.
\end{mainthm}

An admissible value of~$X_0$ is given explicitly in~\eqref{eq:X0}.

Theorems~\ref{thm:A} and~\ref{thm:C} together give the following. Assume~$\st$, and consider the forms
$F\in\Fc_n(X)$ for which the equation $F(x,y)=h$ has a solution of size at most $X^n/(\log X)^n$, or more
than $n\,c_4(n)$ solutions. Then the proportion of these forms in~$\Fc_n(X)$ tends to~$0$ as $X\to\infty$.
Since the bound $n\,c_4(n)$ does not depend on~$h$, it can replace the bound of~\cite{Ak15} in the argument
of Akhtari and Bhargava, and we obtain the following theorem.

\begin{mainthm}\label{thm:D}
Assume $\st$ and $n\geq3$, and let $\mathcal B_h(X)$ be the set of $F\in\Fc_n(X)$ for which $F(x,y)=h$
is soluble in $\Kinf^2$ and in $\mathcal O_\p^2$ for every prime~$\p$, but not in $\OK^2$. Then
\[\liminf_{X\to\infty}\frac{\#\mathcal B_h(X)}{\#\Fc_n(X)}>0.\]
\end{mainthm}

For $K=\Q$, Theorem~\ref{thm:D} is~\cite[Theorem~1.2]{AB19} without its condition~(iii), which requires
the forms to be maximal.

We do not prove Conjecture~\ref{conj:100}, but we prove it on average over the right-hand side. For
$H_0\geq1$ we set
\[\Hc(H_0)=\{h\in\OK:\ 0<\abs h\leq H_0\}.\]

\begin{mainthm}\label{thm:E}
Assume $h_K=1$ and $n\geq3$. There are constants $c_5(n,K)$ and $c_6(n,K,\varepsilon)$, depending only on
the indicated parameters, such that the following holds. For every $H_0\geq1$,
\[\limsup_{X\to\infty}\frac1{\#\Hc(H_0)}\sum_{h\in\Hc(H_0)}\frac{N_h(X)}{\#\Fc_n(X)}
\leq\frac{c_4(n)\,(2H_0^{1/n}+1)^d}{\#\Hc(H_0)}\leq c_5(n,K)\,H_0^{d/n-d},\]
and, for every $\varepsilon>0$,
\[\limsup_{X\to\infty}\frac1{\#\Hc(H_0)}\sum_{h\in\Hc(H_0)}\frac{N_h(X)}{L_h(X)}
\leq c_6(n,K,\varepsilon)\,H_0^{d/n-d+\varepsilon}.\]
Consequently, for every $\eta>0$, the set of $h\in\OK\setminus\{0\}$ such that
$\liminf_{X\to\infty}N_h(X)/L_h(X)>\eta$ has natural density zero in~$\OK$.
\end{mainthm}

The second bound relies on the lower bound $\rho_K(h)\geq c_8(n,K,\varepsilon)\,N(h)^{-\varepsilon}$ of
Lemma~\ref{lem:rho}. Note that some loss is unavoidable here. Indeed, let $\q$ be a prime ideal such that
$\q\parallel h$, and assume that the reduction of~$F$ modulo~$\q$ has no root in $\PP^1(\OK/\q)$. Then
every non-zero value of~$F$ on~$\mathcal O_\q^2$ has a $\q$-adic valuation divisible by~$n$, so $F$ does
not represent~$h$ over~$\mathcal O_\q$. Hence $\rho_K(h)$ tends to~$0$ when $h$ runs over the squarefree
elements with $\omega(h)\to\infty$.

Finally, Conjecture~\ref{conj:100} reduces to a lattice point problem.

\begin{maincor}\label{cor:F}
Assume $\st$ and $n\geq3$, and let $P_h(X)$ be the number of $x\in\OK^2$ with $\nrm x\geq X^{n-1/2}$ such
that $F(x)=h$ for some $F\in\Fc_n(X)$ with $\disc F\neq0$. Then Conjecture~\ref{conj:100} holds for~$h$ if
and only if $P_h(X)/X^{d(n+1)}\to0$ as $X\to\infty$.
\end{maincor}

We explain in Section~\ref{sec:heuristic} why $P_h(X)$ should be much smaller than~$X^{d(n+1)}$. A
heuristic argument suggests that $P_h(X)$ is at most a constant times $X^{dn-d(n-2)(n-1/2)}$. For $n=3$
the exponent is $d/2$, and for $n\geq4$ it is negative. The difficulty is that a single congruence, as in
the proof of Theorem~\ref{thm:A}, only shows that the number of points counted by~$P_h(X)$ of size at
most~$Y$ is at most a constant times $X^dY^d(1+\log Y)^{n-1}$.

\begin{remark}\label{rem:marques}
Let $u$ be a primitive pair of size~$R$. By Lemma~\ref{lem:lattice}, the number of forms of height at
most~$X$ taking a given value at~$u$ is at most $(4nX/R+1)^{dn}$. The term~$+1$ cannot be removed: a pair
of size $R>2nX$ may carry one form. As far as we can see, the argument announced in~\cite{Ma25} over~$\Z$
uses a bound of the form $CX^n/R^n$ for all pairs. Such a bound holds
for $R\leq2nX$, and the pairs of bounded size are treated separately. But the sum of~$1$ over all
primitive pairs diverges, so the solutions of size larger than $2nX$ do not seem to be covered. By
Theorem~\ref{thm:A} and Corollary~\ref{cor:F}, the whole difficulty of Conjecture~\ref{conj:100} lies in
the solutions of norm at least $X^{n-1/2}$.
\end{remark}

\begin{remark}
We restrict ourselves to~$\Q$ and the imaginary quadratic fields for two reasons: the unit group is
finite, and there is only one archimedean place. This keeps simple the geometry of numbers in
Sections~\ref{sec:lattice} to~\ref{sec:B}, and the application of the subspace theorem in
Section~\ref{sec:C}. We expect the methods to extend to other number fields, with heights taken over all
archimedean places.
\end{remark}

\subsection{Comparison with Akhtari's method}\label{sec:compare}
Akhtari's bounds~\cite{Ak15} concern a fixed form $F\in\Z[x,y]$. She splits the primitive solutions of
$\abs{F(x,y)}\leq m$ with $y>0$ into three classes, according to the size of~$y$ compared with the Mahler
measure~$M(F)$ of $F(t,1)$.
\begin{itemize}
\item The small solutions, with $y<M(F)^2$, are counted by an argument going back to Evertse--Győry and
Stewart, applied to an equivalent form of minimal Mahler measure.
\item The medium solutions, with $M(F)^2\leq y<M(F)^{1+(n-1)^2}$, are treated with the Lewis--Mahler
inequality, in the form given by Bombieri and Schmidt, and a gap principle.
\item The large solutions are treated with an exponential gap principle and linear forms in logarithms.
\end{itemize}
The resulting bounds are explicit and linear in~$n$. However, the bounds for all solutions
\cite[Theorems~1.1 and~1.2]{Ak15} require $m$ to be small compared with $\abs{\disc F}$. This condition
comes from the small and medium solutions. The bound for the large solutions \cite[Theorem~1.7]{Ak15}
does not need it.

We proceed differently for the solutions which are not too large. Instead of bounding the solutions of
each form, we show in Theorem~\ref{thm:A} that almost no form has a solution of size at most
$X^n/(\log X)^n$. For this, we count the forms of height at most~$X$ that take a given value at a given
point. These forms are the points of a translate of a lattice that lie in a box (Lemma~\ref{lem:lattice}).
For the points of size larger than $2nX$, we use a congruence argument (Section~\ref{sec:congruence}).

This argument treats all forms at once, and it needs no condition on the discriminant. This is why the
condition relating~$m$ and $\disc F$ does not appear in our proof of Theorem~\ref{thm:D}. The same argument
gives Theorems~\ref{thm:B} and~\ref{thm:E}, which are statements on families of forms.

For the solutions of norm at least $X^{n-1/2}$, we argue form by form, as Akhtari does. But instead of gap
principles and linear forms in logarithms, we use the quantitative subspace theorem of Evertse and
Schlickewei~\cite{ES02}; in two variables, it is a quantitative form of Roth's theorem. It applies to~$\Q$
and to the imaginary quadratic fields alike, while Akhtari's arguments are written over~$\Z$. Over~$\Q$,
her bound for the large solutions gives Theorem~\ref{thm:C} for irreducible forms, with the explicit
constant $c_4(n)=22n$; see Remark~\ref{rem:akhtari}.

\subsection*{Plan of the article}
Theorems~\ref{thm:A} and~\ref{thm:B} are proved in Sections~\ref{sec:A} and~\ref{sec:B}, after some
preparations in Sections~\ref{sec:notation}, \ref{sec:lattice} and~\ref{sec:congruence}. We fix the
notation in Section~\ref{sec:notation}. In Section~\ref{sec:lattice} we study the forms taking a given
value at a point, and in Section~\ref{sec:congruence} we prove a congruence lemma. Theorem~\ref{thm:C} is
proved in Section~\ref{sec:C}, Theorem~\ref{thm:D} in Section~\ref{sec:D}, and Theorem~\ref{thm:E} and
Corollary~\ref{cor:F} in Section~\ref{sec:E}; this section also discusses heuristics and what is missing.
Section~\ref{sec:numerics} gives numerical data.

\section{Notation and preliminaries}\label{sec:notation}

Everywhere below, $K$, $n\geq3$ and $h\in\OK\setminus\{0\}$ are fixed. Recall that a non-zero element
of~$\OK$ has absolute value at least~$1$, and that a pair $x\in\OK^2$ is primitive if
$x_1\OK+x_2\OK=\OK$. A primitive pair is non-zero, so its size satisfies $\sz x\geq1$.

We will systematically use the following simple lemma.

\begin{lemma}\label{lem:packing}
Let $S\subset\Kinf$ be a set whose points are pairwise at distance at least $\lambda>0$. Every closed ball
of radius~$r$ in~$\Kinf$ contains at most $(2r/\lambda+1)^d$ points of~$S$. In particular it contains at
most $(2r+1)^d$ elements of~$\OK$, and at most $3^d$ elements of any class modulo $v\OK$ if $r=\abs v$.
\end{lemma}

\begin{proof}
Consider the open balls of radius $\lambda/2$ centred at the points of~$S$ that lie in our ball. They are
disjoint, and they are contained in the concentric ball of radius $r+\lambda/2$. Comparing the volumes, we
obtain the first statement.

The second statement follows, because distinct elements of~$\OK$ are at distance at least~$1$, and
distinct elements of a class modulo $v\OK$ are at distance at least~$\abs v$.
\end{proof}

In particular, $N_K(X)\leq(2X+1)^d\leq3^dX^d$ for $X\geq1$. In the other direction, since $N_K(X)\geq1$
for all $X\geq0$, the limit~\eqref{eq:NK} shows that there is a constant $b_K>0$, depending only on~$K$,
such that
\begin{equation}\label{eq:NKlower}
N_K(X)\geq b_KX^d\qquad\text{for all }X\geq1.
\end{equation}
For $K=\Q$ we can take $b_\Q=1$, since $N_\Q(X)=2\lfloor X\rfloor+1\geq X$.

\begin{lemma}\label{lem:decomp}
Assume $\st$, and fix a generator $g$ of each of the $\tau_n(h)$ ideals $\dd$ with $\dd^n\mid h\OK$ (take
$g=1$ if $h$ is a unit, and $g>0$ if $K=\Q$). If $F\in\OK[x,y]$ is a form of degree~$n$ and $x\in\OK^2$
satisfies $F(x)=h$, then $x=gu$ with $u$ primitive and $g$ one of these generators, both uniquely
determined, and $F(u)=h/g^n$.
\end{lemma}

\begin{proof}
Set $\dd=x_1\OK+x_2\OK$. Every term of $F(x)$ belongs to~$\dd^n$, so $\dd^n$ divides $h\OK$. If $h$ is a
unit, then $\dd=\OK$. If $h_K=1$, then $\dd$ is principal. In both cases $\dd=g\OK$ for one of the chosen
generators~$g$, and the pair $u=x/g$ is primitive.

Note that $g$ and~$u$ are uniquely determined: if $x=gu$ with $u$ primitive, then $g\OK=\dd$. Finally,
$F(u)=F(x)/g^n=h/g^n$.
\end{proof}

\paragraph{Discriminants.} Recall that, if $F=\prod_{i=1}^n(\beta_ix-\alpha_iy)$ over~$\C$, then
\[\disc F=\prod_{i<j}(\alpha_i\beta_j-\alpha_j\beta_i)^2.\]
This is a polynomial in $a_0,\dots,a_n$ with integer coefficients, homogeneous of degree $2n-2$. It
satisfies
\[\disc(F\circ\gamma)=(\det\gamma)^{n(n-1)}\disc F,\qquad\disc(\lambda F)=\lambda^{2n-2}\disc F\]
for $\gamma\in\GL_2(\C)$ and $\lambda\in\C$. For $F\in\OK[x,y]$ we have $\disc F\in\OK$; in particular,
$\abs{\disc F}\geq1$ if $\disc F\neq0$.

Since $\disc$ is a non-zero polynomial of total degree $2n-2$, the Schwartz--Zippel lemma, applied to the
finite subset $\OK\cap D(X)$ of the field~$K$, gives
\begin{equation}\label{eq:disczero}
\#\{F\in\Fc_n(X):\ \disc F=0\}\leq(2n-2)\,N_K(X)^n=\frac{2n-2}{N_K(X)}\,\#\Fc_n(X).
\end{equation}
In particular, the proportion of the forms with $\disc F=0$ in~$\Fc_n(X)$ tends to~$0$ as $X\to\infty$.

\section{Forms taking a given value at a point}\label{sec:lattice}

In this section we study the forms of height at most~$X$ that take a given value at a given primitive
pair. We start with a simple factorisation lemma.

\begin{lemma}\label{lem:factor}
Let $u\in\OK^2$ be primitive and let $B\in\OK[x,y]$ be a form of degree~$n$ with $B(u)=0$. Then
$B=(u_2x-u_1y)E$ with $E\in\OK[x,y]$ a form of degree $n-1$.
\end{lemma}

\begin{proof}
Since $u$ is primitive, there exist $s,t\in\OK$ such that $u_1s+u_2t=1$. We set
\[\gamma=\begin{pmatrix}u_1&-t\\u_2&s\end{pmatrix}\in\SL_2(\OK).\]
The form $B\circ\gamma$ has coefficients in~$\OK$, and its coefficient of $x^n$ is $B(u)=0$. Hence
$B\circ\gamma=y\,E'$ with $E'\in\OK[x,y]$. Since
\[\gamma^{-1}=\begin{pmatrix}s&t\\-u_2&u_1\end{pmatrix},\]
applying $\gamma^{-1}$ we obtain $B=(u_1y-u_2x)\,(E'\circ\gamma^{-1})$. Taking $E=-E'\circ\gamma^{-1}$, we
are done.
\end{proof}

\begin{lemma}\label{lem:lattice}
Let $u\in\OK^2$ be primitive of size $R$. For all $X\geq0$ and $c\in\OK$,
\[\#\{F\in\Fc_n(X):\ F(u)=c\}\leq\bigl(4nX/R+1\bigr)^{dn}.\]
In particular there is at most one such form if $R>2nX$.
\end{lemma}

\begin{proof}
Let $F_0$ and~$F$ be two such forms. Since $(F-F_0)(u)=0$, Lemma~\ref{lem:factor} gives
\[F-F_0=(u_2x-u_1y)E,\qquad E=\sum_{i=0}^{n-1}b_ix^{n-1-i}y^i\in\OK[x,y].\]
The coefficients of $F-F_0$ are
\[c_0=u_2b_0,\qquad c_i=u_2b_i-u_1b_{i-1}\quad(1\leq i\leq n-1),\qquad c_n=-u_1b_{n-1},\]
and they are all of absolute value at most $2X$.

Assume that $\abs{u_2}=R$. Then $\abs{b_0}\leq2X/R$ and $\abs{b_i}\leq2X/R+\abs{b_{i-1}}$ for
$1\leq i\leq n-1$. It follows that
\[\abs{b_i}\leq2(i+1)X/R\leq2nX/R\qquad(0\leq i\leq n-1).\]
If $\abs{u_1}=R$, we obtain the same bound in the same way, starting from~$c_n$.

Now fix~$F_0$. Then the form~$F$ is determined by $(b_0,\dots,b_{n-1})$. Each~$b_i$ belongs to the ball of
radius $2nX/R$ centred at~$0$, which contains at most $(4nX/R+1)^d$ elements of~$\OK$ by
Lemma~\ref{lem:packing}. This proves the first statement.

If $R>2nX$, then $\abs{b_i}<1$, so $b_i=0$ for all~$i$, and $F=F_0$. The proof is complete.
\end{proof}

\begin{lemma}\label{lem:two}
Let $u,u'\in\OK^2$ be primitive and not proportional. For all $c,c'\in\OK$,
\[\#\{F\in\Fc_n(X):\ F(u)=c,\ F(u')=c'\}\leq N_K(X)^{n-1}.\]
\end{lemma}

\begin{proof}
The vector $w(u)$ determines the point $(u_1:u_2)$ of $\PP^1(K)$. Hence $w(u)$ and $w(u')$ are linearly
independent over~$K$, and there are indices $i\neq j$ such that
\[w_i(u)w_j(u')-w_j(u)w_i(u')\neq0.\]
Fix the coefficients $a_l$ with $l\neq i,j$. Then the two conditions $F(u)=c$ and $F(u')=c'$ form a linear
system in $(a_i,a_j)$ with non-zero determinant, so they determine $(a_i,a_j)$. Since there are at most
$N_K(X)^{n-1}$ choices for the other coefficients, we are done.
\end{proof}

\begin{lemma}\label{lem:slice}
Let $u\in\OK^2$ be primitive and $c\in\OK$. There is a constant $C(u,c)$, depending only on $n$, $K$,
$u$ and~$c$, such that for all $X\geq1$
\[\Bigl|\#\{F\in\Fc_n(X):\ F(u)=c\}-\nu_K(u)X^{dn}\Bigr|\leq C(u,c)\,X^{dn-1}.\]
Moreover $\nu_K(u)=V_K^{n+1}\varphi_u(0)/\covol(\OK)^n$ and $\nu_K(u)\leq(4n/\sz u)^{dn}$.
\end{lemma}

\begin{proof}
Write $w=w(u)$ and $W=W_u$. We identify $\Kinf^{n+1}$ with $\R^{d(n+1)}$, with the inner product
$\mathrm{Re}\sum_it_i\bar s_i$. The orthogonal complement $W^\perp$ of the $\Kinf$-hyperplane~$W$ is the
$\Kinf$-line spanned by~$\bar w$, and the orthogonal projection onto this line is
\[t\longmapsto\Bigl(\sum_it_iw_i\Bigr)\frac{\bar w}{\nrm w^2}.\]

We first compute the covolume of the lattice $\Lambda=\OK^{n+1}\cap W$ in~$W$. The map
\[\psi:\OK^{n+1}\to\OK,\qquad a\longmapsto\sum_ia_iw_i\]
is onto. Indeed, its image is the ideal generated by the~$w_i$; this ideal contains $u_1^n$ and $u_2^n$,
and $u_1^n\OK+u_2^n\OK=\OK$. Hence $\OK^{n+1}$ projects onto the lattice $\{z\bar w/\nrm w^2:z\in\OK\}$,
whose covolume in $W^\perp$ is $\covol(\OK)/\nrm w^d$. Since $\Lambda=\ker\psi$, it follows that
\[\covol(\Lambda)=\frac{\covol(\OK)^{n+1}\,\nrm w^d}{\covol(\OK)}=\covol(\OK)^n\,\nrm w^d.\]

Now choose $a^*\in\OK^{n+1}$ with $\psi(a^*)=c$, and a $\Z$-basis of~$\Lambda$. This gives an injective
linear map $M:\R^{dn}\to W$ with $\abs{\det M}=\covol(\Lambda)$. The forms to be counted correspond to the
integer points of the convex set
\[P_X=\bigl\{z\in\R^{dn}:\ a^*+Mz\in D(X)^{n+1}\bigr\}.\]
Since $M$ is injective, there is a constant $C_1$, depending only on $n$, $K$, $u$ and~$c$, such that
$P_X$ is contained in the ball of radius $C_1X$ centred at~$0$ for all $X\geq1$. Hence Davenport's
lemma~\cite{Da51} gives
\[\bigl|\#(P_X\cap\Z^{dn})-\vol(P_X)\bigr|\leq C_2X^{dn-1}\qquad(X\geq1),\]
where $C_2$ depends only on $n$, $K$, $u$ and~$c$.

It remains to compare $\vol(P_X)$ with $\nu_K(u)X^{dn}$. For $s\in W^\perp$ we set
$f(s)=\vol_{dn}\bigl(D^{n+1}\cap(s+W)\bigr)$. Denote by~$s_X$ the orthogonal projection of $a^*/X$
onto~$W^\perp$. Then
\[\vol(P_X)=\frac{\vol_{dn}\bigl(D(X)^{n+1}\cap(a^*+W)\bigr)}{\covol(\Lambda)}
=\frac{X^{dn}f(s_X)}{\covol(\Lambda)},\qquad\nu_K(u)=\frac{f(0)}{\covol(\Lambda)}.\]
By the Brunn--Minkowski inequality~\cite{Ga02}, the function $f^{1/(dn)}$ is concave on the support
of~$f$, and this support is a convex set containing a neighbourhood of~$0$. Hence $f$ is Lipschitz on a
neighbourhood of~$0$: there are $s_0>0$ and $L>0$ such that $\abs{f(s)-f(0)}\leq L\nrm s$ for
$\nrm s\leq s_0$. Since $\nrm{s_X}\leq\nrm{a^*}/X$, we obtain
\[\bigl|\vol(P_X)-\nu_K(u)X^{dn}\bigr|\leq\frac{L\nrm{a^*}}{\covol(\Lambda)}\,X^{dn-1}
\qquad\text{for }X\geq\nrm{a^*}/s_0.\]
For $1\leq X\leq\nrm{a^*}/s_0$, both $\#(P_X\cap\Z^{dn})$ and $\nu_K(u)X^{dn}$ are bounded by a constant
depending only on $n$, $K$, $u$ and~$c$. This proves the first statement.

Let us prove the second statement. The real linear map
\[L_w:\R^{d(n+1)}\to\R^d=\Kinf,\qquad t\longmapsto\sum_it_iw_i\]
satisfies $L_wL_w^{\mathsf T}=\nrm w^2\,I_d$. Let $U$ be uniformly distributed on $D^{n+1}$. By the coarea
formula, the density of $L_w(U)$ at~$0$ is
\[\varphi_u(0)=\frac{\vol_{dn}(D^{n+1}\cap W)}{V_K^{n+1}\nrm w^d},\]
and this gives the expression of $\nu_K(u)$ in terms of $\varphi_u(0)$.

Finally, by Lemma~\ref{lem:lattice} and the first statement, we have
\[\nu_K(u)X^{dn}\leq(4nX/\sz u+1)^{dn}+C(u,c)X^{dn-1}.\]
Dividing by $X^{dn}$ and letting $X\to\infty$, we obtain $\nu_K(u)\leq(4n/\sz u)^{dn}$.
\end{proof}

\section{A congruence lemma}\label{sec:congruence}

For a non-zero ideal $\mathfrak a$ of~$\OK$ we denote by $\omega(\mathfrak a)$ the number of prime ideals
dividing~$\mathfrak a$, and we write $\omega(v)=\omega(v\OK)$ for $v\in\OK\setminus\{0\}$. Further, we
denote by $s_n$ the number of prime ideals dividing $n\OK$, and we set $c_n'=n^{3s_n}$.

\begin{lemma}\label{lem:congruence}
Let $v,a\in\OK\setminus\{0\}$ and $h'\in\OK\setminus\{0\}$. Then
\[\#\bigl\{u\in\OK:\ \abs u\leq\abs v,\ u\OK+v\OK=\OK,\ au^n\equiv h'\pmod v\bigr\}
\leq3^d\,c_n'\,N(h')\,n^{\omega(v)}.\]
\end{lemma}

\begin{proof}
Set $\mathfrak v=v\OK$, and denote by~$S$ the set of classes $\bar u\in(\OK/\mathfrak v)^\times$ such that
$a\bar u^n=\bar h'$. We may assume that $S$ is not empty. We fix $\bar u_0\in S$, and we set
\[\mathfrak g=a\OK+\mathfrak v,\qquad\mathfrak v'=\mathfrak v\mathfrak g^{-1}.\]
Since $h'=au_0^n-(au_0^n-h')$ belongs to~$\mathfrak g$, the ideal $\mathfrak g$ divides $h'\OK$; in
particular $N(\mathfrak g)\leq N(h')$.

Now let $\bar u\in S$. Then $a(u^n-u_0^n)\in\mathfrak v$. Comparing the valuations at each prime ideal, we
see that this is equivalent to $u^n-u_0^n\in\mathfrak v'$. Hence
\[(uu_0^{-1})^n\equiv1\pmod{\mathfrak v'}.\]
In other words, the class of~$u$ modulo~$\mathfrak v'$ belongs to $u_0T(\mathfrak v')$, where
$T(\mathfrak b)$ denotes the group of $n$-th roots of unity in $(\OK/\mathfrak b)^\times$. Each class
modulo~$\mathfrak v'$ contains $N(\mathfrak v)/N(\mathfrak v')=N(\mathfrak g)$ classes modulo~$\mathfrak v$.
It follows that
\begin{equation}\label{eq:S}
\#S\leq N(h')\,\#T(\mathfrak v').
\end{equation}

It remains to bound $\#T(\mathfrak v')$. By the Chinese remainder theorem, $T(\mathfrak v')$ is the
product of the groups $T(\p^e)$ for $\p^e\parallel\mathfrak v'$. Let $\p^e\parallel\mathfrak v'$, and let
$p$ be the characteristic of $\OK/\p=\F_q$. Then
\[(\OK/\p^e)^\times\simeq\F_q^\times\times U^{(1)}/U^{(e)},\qquad\text{where}\quad
U^{(j)}=1+\p^j\mathcal O_\p.\]
The cyclic group $\F_q^\times$ has at most $n$ elements of order dividing~$n$. The group
$U^{(1)}/U^{(e)}$ is a finite $p$-group.
\begin{itemize}
\item If $p\nmid n$, the $n$-torsion of $U^{(1)}/U^{(e)}$ is trivial.
\item If $p\mid n$, the group $U^{(1)}/U^{(e)}$ is a quotient of
$U^{(1)}\simeq\mu_{p^\infty}(K_\p)\times\Z_p^{[K_\p:\Q_p]}$ \cite[Ch.~II, Prop.~5.7]{Ne99}. Hence it is
generated by at most $1+[K_\p:\Q_p]\leq3$ elements, one of them for the cyclic group
$\mu_{p^\infty}(K_\p)$. Recall that a finite abelian $p$-group generated by $r$ elements has at most
$p^{rv}$ elements killed by $p^v$. Hence $U^{(1)}/U^{(e)}$ has at most $p^{3v_p(n)}\leq n^3$ elements
killed by $p^{v_p(n)}$.
\end{itemize}
Thus $\#T(\p^e)\leq n$ if $\p\nmid n$, and $\#T(\p^e)\leq n^4$ if $\p\mid n$. Consequently,
\[\#T(\mathfrak v')\leq c_n'\,n^{\omega(\mathfrak v')}\leq c_n'\,n^{\omega(v)}.\]

Finally, if the pair $(u,v)$ is primitive, then the class of~$u$ modulo~$v$ belongs to
$(\OK/\mathfrak v)^\times$. By Lemma~\ref{lem:packing}, each class modulo~$v$ contains at most $3^d$
elements of absolute value at most~$\abs v$. Together with~\eqref{eq:S}, this proves the lemma.
\end{proof}

\begin{lemma}\label{lem:divisor}
Put $c_K=3^dh_K$. For $Y\geq1$,
\[\sum_{\substack{v\in\OK\\0<\abs v\leq Y}}n^{\omega(v)}\leq w_K\,c_K^n\,Y^d(1+d\log Y)^{n-1}.\]
\end{lemma}

\begin{proof}
Denote by $I(t)$ the number of ideals of~$\OK$ of norm at most~$t$. We first show that
\begin{equation}\label{eq:It}
I(t)\leq c_Kt\qquad(t\geq1).
\end{equation}
For each ideal class we fix an integral ideal~$\mathfrak c$ in the inverse class. The ideals~$\mathfrak a$
of the class with $N\mathfrak a\leq t$ correspond to the principal ideals $z\OK=\mathfrak a\mathfrak c$ with
$z\in\mathfrak c$ and $N(z)\leq tN(\mathfrak c)$. The non-zero elements of~$\mathfrak c$ have absolute
value at least $N(\mathfrak c)^{1/d}$, so Lemma~\ref{lem:packing} shows that there are at most
$(2t^{1/d}+1)^d/w_K$ such principal ideals. Summing over the $h_K$ classes, we obtain
$I(t)\leq h_K(2t^{1/d}+1)^d/w_K\leq c_Kt$.

By~\eqref{eq:It} and partial summation, we have
\[\sum_{N\mathfrak b\leq T}\frac1{N\mathfrak b}\leq c_K(1+\log T)\qquad(T\geq1).\]

Now denote by $d_n(\mathfrak a)$ the number of ordered factorisations
$\mathfrak a=\mathfrak a_1\cdots\mathfrak a_n$. This function is multiplicative, and
$d_n(\p^k)=\binom{k+n-1}{n-1}\geq n$ for $k\geq1$; hence $n^{\omega(\mathfrak a)}\leq d_n(\mathfrak a)$.
Summing first over~$\mathfrak a_n$ with~\eqref{eq:It}, we obtain
\[\sum_{N\mathfrak a\leq T}n^{\omega(\mathfrak a)}\leq\sum_{N\mathfrak a\leq T}d_n(\mathfrak a)
\leq c_KT\Bigl(\sum_{N\mathfrak b\leq T}\frac1{N\mathfrak b}\Bigr)^{n-1}\leq c_K^nT(1+\log T)^{n-1}.\]
Since each non-zero principal ideal has $w_K$ generators, we are done: take $T=Y^d$.
\end{proof}

\section{Small solutions: proof of Theorem~\ref{thm:A}}\label{sec:A}

We start with a simple counting remark. For every integer $r\geq1$, the number of pairs $x\in\OK^2$ with
$r\leq\sz x<r+1$ is at most $B_dr^{2d-1}$, where $B_1=8$ and $B_2=1200$.

Indeed, for $d=1$ there are exactly $8r$ such pairs. Now let $d=2$. One coordinate of~$x$ lies in the
annulus $r\leq\abs z<r+1$; by the argument of Lemma~\ref{lem:packing}, this annulus contains at most
$8(2r+1)$ elements of~$\OK$. The other coordinate lies in the disc $\abs z<r+1$, which contains at most
$(2r+3)^2$ elements of~$\OK$. Hence the number of such pairs is at most
\[16(2r+1)(2r+3)^2\leq1200\,r^3.\]

We will prove Theorem~\ref{thm:A} with the constants
\begin{equation}\label{eq:constants}
c_1=B_d(8n)^{dn}\zeta(dn-2d+1),\qquad c_2=B_d(\abs h+1)^{2d},\qquad
c_3=2\cdot9^d\,c_n'\,N(h)\,w_K\,c_K^n.
\end{equation}

Let $F$ be a form counted by $N_h(X;Y)$. By Lemma~\ref{lem:decomp}, we have $F(u)=h'$, where $h'=h/g^n$
for one of the $\tau_n(h)$ generators~$g$, and $u$ is a primitive pair of size at most
$Y/\abs g\leq Y$. Note that $\abs{h'}\leq\abs h$ and $N(h')\leq N(h)$. Hence it suffices to prove the
following: for each such~$h'$, the number of forms $F\in\Fc_n(X)$ such that $F(u)=h'$ for some primitive
pair~$u$ of size at most~$Y$ is at most
\begin{equation}\label{eq:butA}
c_1X^{dn}+c_2+c_3X^dY^d(1+d\log Y)^{n-1}.
\end{equation}

We denote by~$R$ the size of~$u$, and we split the pairs~$u$ into three ranges. The three terms
of~\eqref{eq:butA} correspond to these three ranges.

\subsection{The pairs of size \texorpdfstring{$R\leq2nX$}{R ≤ 2nX}}
By Lemma~\ref{lem:lattice}, the number of forms of~$\Fc_n(X)$ taking the value~$h'$ at such a pair is at
most
\[(4nX/R+1)^{dn}\leq(8nX/R)^{dn}.\]
We group together the pairs with $r\leq R<r+1$, for each integer $r\geq1$. By the counting remark above,
we obtain at most
\[\sum_{r\geq1}B_dr^{2d-1}\Bigl(\frac{8nX}r\Bigr)^{dn}=B_d(8n)^{dn}\zeta(dn-2d+1)\,X^{dn}=c_1X^{dn}\]
forms. The series converges, because $dn-2d+1=d(n-2)+1\geq2$.

\subsection{The pairs of size \texorpdfstring{$2nX<R<\abs h+1$}{2nX < R < |h|+1}}
By Lemma~\ref{lem:lattice}, each of these pairs carries at most one form. By the counting remark, the
number of these pairs is at most
\[\sum_{1\leq r<\abs h+1}B_dr^{2d-1}\leq B_d(\abs h+1)^{2d}=c_2.\]

\subsection{The pairs of size \texorpdfstring{$R>2nX$ and $R\geq\abs h+1$}{R > 2nX and R ≥ |h|+1}}
Again, each of these pairs carries at most one form, so it suffices to count the pairs which carry a form.
Replacing $F(x,y)$ by $F(y,x)$, which does not change the height, we may assume that
$\abs{u_2}=R\geq\abs{u_1}$; this costs a factor~$2$.

Reducing the equation $F(u)=h'$ modulo~$u_2$, we obtain
\begin{equation}\label{eq:congA}
a_0u_1^n\equiv h'\pmod{u_2}.
\end{equation}
Note that $a_0\neq0$. Indeed, if $a_0=0$, then~\eqref{eq:congA} gives $u_2\mid h'$, which is impossible,
because $0<\abs{h'}<\abs{u_2}$.

There are at most $N_K(X)\leq3^dX^d$ choices for~$a_0$. For each of them and each~$u_2$,
Lemma~\ref{lem:congruence} shows that at most $3^dc_n'N(h)n^{\omega(u_2)}$ elements~$u_1$ satisfy
\eqref{eq:congA}, $\abs{u_1}\leq\abs{u_2}$ and $u_1\OK+u_2\OK=\OK$. Summing over~$u_2$ with
Lemma~\ref{lem:divisor}, we find that the number of pairs is at most
\[2\cdot3^dX^d\cdot3^dc_n'N(h)\cdot w_Kc_K^nY^d(1+d\log Y)^{n-1}=c_3X^dY^d(1+d\log Y)^{n-1}.\]
This proves~\eqref{eq:butA}, and the inequality of Theorem~\ref{thm:A} follows.

\subsection{End of the proof}
It remains to prove the last assertion of Theorem~\ref{thm:A}. By~\eqref{eq:NKlower}, we have
$\#\Fc_n(X)=N_K(X)^{n+1}\geq b_K^{n+1}X^{d(n+1)}$ for $X\geq1$. Hence the inequality of
Theorem~\ref{thm:A} gives
\begin{equation}\label{eq:propA}
\frac{N_h(X;Y)}{\#\Fc_n(X)}\leq\frac{\tau_n(h)}{b_K^{n+1}}\Bigl(\frac{c_1}{X^d}+\frac{c_2}{X^{d(n+1)}}
+c_3\,\frac{Y^d(1+d\log Y)^{n-1}}{X^{dn}}\Bigr).
\end{equation}
Since $1+d\log Y\leq d(1+\log Y)$, the right-hand side tends to~$0$ as $X\to\infty$ when
$Y^d(1+\log Y)^{n-1}/X^{dn}\to0$.

Now let $Y=X^n/(\log X)^n$ with $X\geq e$. Then $1\leq Y\leq X^n$, so that
$1+d\log Y\leq1+dn\log X\leq2dn\log X$, and
\[Y^d(1+d\log Y)^{n-1}\leq(2dn)^{n-1}\frac{X^{dn}}{(\log X)^{dn-n+1}}.\]
Since $X^{-d}(\log X)^{dn-n+1}$ is bounded for $X\geq e$, it follows from~\eqref{eq:propA} that
$N_h(X;Y)/\#\Fc_n(X)\leq C(\log X)^{-(dn-n+1)}$ for $X\geq e$, where $C$ depends only on $n$, $K$ and~$h$.
The proof is complete. \qed

\begin{remark}\label{rem:primitive}
Without assuming $\st$, the proof shows that the number of $F\in\Fc_n(X)$ for which $F(u)=h$ for some
\emph{primitive} $u$ of size at most~$Y$ is at most $c_1X^{dn}+c_2+c_3X^dY^d(1+d\log Y)^{n-1}$.
\end{remark}

\section{The asymptotic formula: proof of Theorem~\ref{thm:B}}\label{sec:B}

Note first of all that the series $\kappa_{n,K}$ converges. Indeed, by Lemma~\ref{lem:slice} we have
$\nu_K(u)\leq(4n/\sz u)^{dn}$, and by the counting remark of Section~\ref{sec:A} there are at most
$B_dr^{2d-1}$ pairs of size in $[r,r+1)$. Hence
\[\kappa_{n,K}=\sum_u\nu_K(u)\leq\sum_{r\geq1}B_dr^{2d-1}\Bigl(\frac{4n}r\Bigr)^{dn}<\infty.\]
For $R_0\geq1$ we consider the partial sum
\[\kappa_{n,K}(R_0)=\sum_{\sz u\leq R_0}\nu_K(u).\]
The same computation shows that
\begin{equation}\label{eq:queue}
0\leq\kappa_{n,K}-\kappa_{n,K}(R_0)\leq B_d(4n)^{dn}\sum_{r\geq\lfloor R_0\rfloor}r^{2d-1-dn}.
\end{equation}
The right-hand side tends to~$0$ as $R_0\to\infty$.

\subsection{The first formula}
We denote by~$S(X)$ the sum on the left-hand side of the first formula. By Lemma~\ref{lem:decomp},
\[S(X)=\sum_g\ \sum_{\substack{u\ \mathrm{primitive}\\ \sz u\leq Y/\abs g}}
\#\{F\in\Fc_n(X):\ F(u)=h/g^n\},\]
where $g$ runs over the $\tau_n(h)$ generators of Lemma~\ref{lem:decomp}. Fix $R_0\geq1$. We write
$S(X)=S_1(X)+S_2(X)$, where $S_1(X)$ is the contribution of the pairs~$u$ of size at most~$R_0$, and
$S_2(X)$ the contribution of the other pairs.

Since $Y\to\infty$, we may assume that $Y\geq R_0\abs h$. Then $Y/\abs g\geq R_0$ for all~$g$, because
$\abs g\leq\abs h$. Hence $S_1(X)$ contains all the pairs~$u$ of size at most~$R_0$, and
Lemma~\ref{lem:slice} gives
\[\bigl|S_1(X)-\tau_n(h)\,\kappa_{n,K}(R_0)\,X^{dn}\bigr|\leq C(R_0)\,X^{dn-1},\]
where $C(R_0)$ depends only on $n$, $K$, $h$ and~$R_0$.

Now consider $S_2(X)$. We may also assume that $2nX\geq\abs h+1$. Then the second range in the proof of
Theorem~\ref{thm:A} is empty, and the argument of Section~\ref{sec:A} gives
\[S_2(X)\leq\tau_n(h)\Bigl(B_d(8nX)^{dn}\sum_{r\geq\lfloor R_0\rfloor}r^{2d-1-dn}
+c_3X^dY^d(1+d\log Y)^{n-1}\Bigr).\]
By the hypothesis on~$Y$, the last term divided by $X^{dn}$ tends to~$0$ as $X\to\infty$. We obtain
\[\limsup_{X\to\infty}\Bigl|\frac{S(X)}{X^{dn}}-\tau_n(h)\,\kappa_{n,K}(R_0)\Bigr|
\leq\tau_n(h)\,B_d(8n)^{dn}\sum_{r\geq\lfloor R_0\rfloor}r^{2d-1-dn}.\]
Letting $R_0\to\infty$ and using~\eqref{eq:queue}, we obtain the first formula.

\subsection{The second formula}
In the second formula each form is counted only once, so we use inclusion--exclusion. Fix $R_0\geq1$. For
$g$ as in Lemma~\ref{lem:decomp} and $u$ primitive of size at most~$R_0$, we consider the condition
\[C_{g,u}:\qquad F(u)=h/g^n.\]
Let us compare these conditions.
\begin{itemize}
\item Let $\zeta\in\OK^\times$. Then $C_{g,\zeta u}$ is the condition $F(u)=\zeta^{-n}h/g^n$. It coincides
with $C_{g,u}$ if $\zeta^n=1$, and it is incompatible with $C_{g,u}$ otherwise.
\item If $g\neq g'$, the conditions $C_{g,u}$ and $C_{g',\zeta u}$ are incompatible, because $g^n$ and
$g'^n$ generate different ideals.
\item Two conditions attached to non-proportional pairs hold simultaneously for at most
$N_K(X)^{n-1}\leq3^{d(n-1)}X^{d(n-1)}$ forms, by Lemma~\ref{lem:two}.
\end{itemize}
Hence the conditions $C_{g,u}$ fall into classes of identical conditions, and each class contains exactly
$e_n$ pairs $(g,u)$. Denote by $N_1(X)$ the number of forms $F\in\Fc_n(X)$ satisfying at least one
condition $C_{g,u}$. By inclusion--exclusion and Lemma~\ref{lem:slice}, we have
\[\bigl|N_1(X)-e_n^{-1}\,\tau_n(h)\,\kappa_{n,K}(R_0)\,X^{dn}\bigr|\leq C'(R_0)\,X^{dn-1},\]
where $C'(R_0)$ depends only on $n$, $K$, $h$ and~$R_0$.

Assume again that $Y\geq R_0\abs h$. Every form satisfying a condition $C_{g,u}$ is counted by
$N_h(X;Y)$, because $\sz{gu}\leq\abs hR_0\leq Y$. Conversely, a form counted by $N_h(X;Y)$ satisfies some
condition $C_{g,u}$, or it has a solution $x=gu$ with $\sz u>R_0$ and $\sz x\leq Y$. The number of forms
of the second kind is at most $S_2(X)$. Hence
\[N_1(X)\leq N_h(X;Y)\leq N_1(X)+S_2(X).\]
Dividing by $X^{dn}$, letting $X\to\infty$ and then $R_0\to\infty$, we obtain the second formula, as in
the proof of the first one. \qed

\subsection{The case \texorpdfstring{$n=3$}{n = 3}}
The law of each~$U_i$ is invariant under multiplication by the elements of~$\Kinf$ of absolute value~$1$.
Hence $\varphi_u(0)$ depends only on $\abs{u_1}$ and~$\abs{u_2}$. Assume that $\abs{u_1}\geq\abs{u_2}$, and
set $\tau=u_2/u_1$. Then
\[\sum_iw_i(u)U_i=u_1^3\bigl(U_0+\tau U_1+\tau^2U_2+\tau^3U_3\bigr).\]
Since $U_0$ has density $1/V_K$ on~$D$, conditioning on $U_1$, $U_2$ and~$U_3$ we obtain
\[\varphi_u(0)=\abs{u_1}^{-3d}\gamma_K\bigl(\abs{u_2}/\abs{u_1}\bigr),\qquad\text{where}\quad
\gamma_K(t)=\frac1{V_K}\Pr\bigl(\abs{tU_1+t^2U_2+t^3U_3}\leq1\bigr).\]
In particular, $\gamma_K(t)=1/V_K$ for $0\leq t\leq t_0$, where $t_0=0.543689\ldots$ is the real root of
$t^3+t^2+t=1$.

For $K=\Q$, the density of a sum of independent uniform random variables is piecewise polynomial. Hence
$\varphi_u(0)$ is a rational number, and it can be computed exactly. For $d=2$, the function $\gamma_K$ is
given by a single integral of areas of intersections of discs.

Assume that $h_K=1$. Then every non-zero pair~$x\in\OK^2$ is of the form $gu$, where $u$ is primitive
and $g$ runs over a set of generators of the non-zero ideals of~$\OK$, and $g$ and~$u$ are unique.
Moreover $\varphi_{gu}(0)=\abs g^{-3d}\varphi_u(0)$. Hence
\[\sum_{x\neq0}\varphi_x(0)=\zeta_K(3)\sum_u\varphi_u(0),\]
so that the sum over the primitive pairs can be computed as a sum over all non-zero pairs. The resulting
constants are given in Table~\ref{tab:CK}.

\section{Large solutions: proof of Theorem~\ref{thm:C}}\label{sec:C}

For non-zero $x,z\in\C^2$ we set
\[\delta(x,z)=\frac{\abs{x_1z_2-x_2z_1}}{\nrm x\,\nrm z}\in[0,1].\]
This number depends only on the points of $\PP^1(\C)$ defined by $x$ and~$z$. It is half the chordal
distance on the Riemann sphere \cite[Ch.~1]{Ah79}; in particular, $\delta$ is a metric on $\PP^1(\C)$.
Note also that, if $x$ is a non-zero integral pair, then $\abs{x_1z_2-x_2z_1}\geq1$ for every integral
pair~$z$ not proportional to~$x$.

\begin{lemma}\label{lem:roots}
Let $F\in\C[x,y]$ be a form of degree $n\geq2$ with $\disc F\neq0$, and write
$F=c\prod_{i=1}^n(\beta_ix-\alpha_iy)$ with $\abs{\alpha_i}^2+\abs{\beta_i}^2=1$ and $Q_i=(\alpha_i,\beta_i)$.
Then:
\begin{enumerate}[label=\textup{(\alph*)}]
\item $\abs{\disc F}=\abs c^{2n-2}\prod_{i<j}\delta(Q_i,Q_j)^2$;
\item $\abs c\leq e^{n/2}(n+1)H(F)$;
\item if $x\in\C^2$ satisfies $F(x)\neq0$ and $i_0$ minimises $\delta(x,Q_i)$, then
\[\delta(x,Q_{i_0})\leq\frac{2^{n-1}\abs{F(x)}\,\abs c^{n-2}}{\nrm x^n\,\abs{\disc F}^{1/2}}.\]
\end{enumerate}
\end{lemma}

\begin{proof}
Item~(a) follows from the formula for $\disc F$ in Section~\ref{sec:notation}, because
$\abs{\alpha_i\beta_j-\alpha_j\beta_i}=\delta(Q_i,Q_j)$.

Let us prove~(b). On the unit sphere $S\subset\C^2$ we have $\abs{F(x)}\leq\sum_i\abs{a_i}\leq(n+1)H(F)$.
Denote by~$\sigma$ the uniform probability measure on~$S$. Each linear form
$L_i(x)=\beta_ix_1-\alpha_ix_2$ is the inner product with a unit vector. Hence, by unitary invariance,
$\abs{L_i(x)}^2$ has the same law as $\abs{x_1}^2$, which is uniform on $[0,1]$. It follows that
\[\int_S\log\abs{L_i}\,d\sigma=\frac12\int_0^1\log t\,dt=-\frac12.\]
Therefore
\[\sup_S\prod_i\abs{L_i}\geq\exp\Bigl(\int_S\sum_i\log\abs{L_i}\,d\sigma\Bigr)=e^{-n/2},\]
and $\abs c\leq e^{n/2}\sup_S\abs F\leq e^{n/2}(n+1)H(F)$.

Now let us prove~(c). We have
\[\abs{F(x)}=\abs c\,\nrm x^n\prod_{i=1}^n\delta(x,Q_i).\]
For $j\neq i_0$, the triangle inequality and the choice of~$i_0$ give
\[\delta(Q_{i_0},Q_j)\leq\delta(Q_{i_0},x)+\delta(x,Q_j)\leq2\delta(x,Q_j).\]
Since all the numbers $\delta(Q_k,Q_l)$ are at most~$1$, it follows that
\[\prod_{j\neq i_0}\delta(x,Q_j)\geq2^{1-n}\prod_{j\neq i_0}\delta(Q_{i_0},Q_j)\geq
2^{1-n}\prod_{k<l}\delta(Q_k,Q_l)=2^{1-n}\frac{\abs{\disc F}^{1/2}}{\abs c^{n-1}}.\]
Combining this with the formula for $\abs{F(x)}$, we obtain~(c).
\end{proof}

We will use the following special case of the quantitative subspace theorem of Evertse and Schlickewei
\cite[Theorem~3.1]{ES02}: two variables, the field~$K$, and the set of places consisting of the
archimedean place of~$K$. Since $[\Kinf:\R]=[K:\Q]$, the normalised absolute value at this place is the
usual absolute value. We regard $\bar\Q$ as the algebraic closure of~$\Q$ in~$\C$, so that this absolute
value extends to~$\bar\Q$ as $\abs\cdot$, as in~\cite[(3.9)]{ES02}. Since the points~$x$ below lie
in~$K^2$, the maximum over $\mathrm{Gal}(\bar\Q/K)$ in~\cite[(3.11)]{ES02} plays no role.

Recall that the height of $x\in\bar\Q^2\setminus\{0\}$ is $H(x)=\prod_w\nrm x_w$. Here the product runs
over all places~$w$ of a number field containing the coordinates of~$x$; we use the Euclidean norm at the
archimedean places and the maximum norm at the finite places, normalised as
in~\cite[(3.1)--(3.2)]{ES02}. Then $H(x)$ does not depend on the number field, and $H(\lambda x)=H(x)$
for $\lambda\in\bar\Q^\times$. For $x\in\OK^2\setminus\{0\}$ we have
\[H(x)=\nrm x\,N(x_1\OK+x_2\OK)^{-1/d}\leq\nrm x.\]
The height $H(L)$ of a linear form~$L$ is the height of its vector of coefficients, and $K(L)$ is the
field generated over~$K$ by the ratios of its coefficients.

\begin{theorem}[{\cite[Theorem~3.1]{ES02}}]\label{thm:ES}
Let $L_1,L_2$ be linearly independent linear forms in two variables with coefficients in~$\bar\Q$, such
that $[K(L_i):K]\leq D$ and $H(L_i)\leq H$ for $i=1,2$, and let $0<\delta<1$. There are at most
$t(D,\delta)$ one-dimensional subspaces of~$K^2$, where $t(D,\delta)$ depends only on $D$ and~$\delta$,
whose union contains every $x\in K^2$ such that
\[\frac{\abs{L_1(x)}\,\abs{L_2(x)}}{\nrm x^2}\leq\abs{\det(L_1,L_2)}\,H(x)^{-2-\delta}\qquad\text{and}\qquad
H(x)>\max\{2^{8/\delta},H\}.\]
\end{theorem}

\begin{proof}[Proof of Theorem~\ref{thm:C}]
We set $c_4(n)=n\,t(n,1/2)$, where $t(D,\delta)$ is as in Theorem~\ref{thm:ES}, and
\[A_0=2^{n-1}e^{n(n-2)/2}(n+1)^{n-2}H_0,\qquad\beta_n=n^2-4n+\frac{13}4.\]
Note that $\beta_n=(n-\frac12)(n-\frac52)-(n-2)>0$. We will show that one can take
\begin{equation}\label{eq:X0}
X_0=\max\Bigl\{(\sqrt2A_0)^{1/\beta_n},\ \bigl(2^{17}H_0^{1/n}\bigr)^{2/(2n-1)},\
\bigl(2\sqrt2\,(n+1)^2H_0^{1/n}\bigr)^{2/(2n-5)}\Bigr\}.
\end{equation}

Let $X\geq X_0$, let $F\in\Fc_n(X)$ with $\disc F\neq0$, and let $x\in\OK^2$ with
$0<\abs{F(x)}\leq H_0$ and $\nrm x\geq X^{n-1/2}$.

We first show that $x$ is a very good approximation to a root of~$F$. We have $\abs{\disc F}\geq1$, and
$\abs c\leq e^{n/2}(n+1)X$ by Lemma~\ref{lem:roots}(b). Hence Lemma~\ref{lem:roots}(c) gives a root
$Q=Q_{i_0}$ of~$F$ such that
\begin{equation}\label{eq:approx}
\delta(x,Q)\leq A_0X^{n-2}\nrm x^{-n}.
\end{equation}

Next we define two linear forms. Write $Q=(\alpha,\beta)$. If $\abs\beta\geq\abs\alpha$, we set
\[\theta=\alpha/\beta,\qquad L_1=X_1-\theta X_2,\qquad L_2=X_2;\]
otherwise we set
\[\theta=\beta/\alpha,\qquad L_1=X_2-\theta X_1,\qquad L_2=X_1.\]
In both cases $\abs{\det(L_1,L_2)}=1$, $\abs{L_2(x)}\leq\nrm x$ and
$\abs{L_1(x)}\leq\sqrt2\,\delta(x,Q)\nrm x$.

We now bound the height of~$L_1$. The number~$\theta$ is a root of $f(t)=F(t,1)$ or of $F(1,t)$, which is a
non-zero polynomial in~$\OK[t]$ of degree at most~$n$. Its Mahler measure satisfies
$M(f)\leq\max_{\abs z=1}\abs{f(z)}\leq(n+1)X$. The minimal polynomial $P_\theta\in\Z[t]$ of~$\theta$
divides $f\bar f\in\Z[t]$, where $\bar f$ is obtained by conjugating the coefficients of~$f$; note that
$\bar f=f$ if $K=\Q$. Therefore $H(\theta)^{\deg\theta}=M(P_\theta)\leq M(f)^2$ \cite[\S1.6]{BG06}. Hence
\[H(L_1)\leq\sqrt2\,H(\theta)\leq\sqrt2\,(n+1)^2X^2,\qquad H(L_2)=1,\qquad
[K(L_1):K]\leq[K(\theta):K]\leq n.\]

We apply Theorem~\ref{thm:ES} with $\delta=1/2$, $D=n$ and $H=\sqrt2(n+1)^2X^2$, and we check its two
conditions. First, by~\eqref{eq:approx},
\[\frac{\abs{L_1(x)}\abs{L_2(x)}}{\nrm x^2}\leq\sqrt2A_0X^{n-2}\nrm x^{-n}\leq\nrm x^{-5/2}
\leq H(x)^{-5/2}.\]
Indeed, the second inequality means that $\nrm x^{n-5/2}\geq\sqrt2A_0X^{n-2}$. Since
$\nrm x\geq X^{n-1/2}$, it suffices that $X^{\beta_n}\geq\sqrt2A_0$, and this holds by~\eqref{eq:X0}.
The last inequality holds because $H(x)\leq\nrm x$.

Second, set $\dd=x_1\OK+x_2\OK$. Then $F(x)\in\dd^n$, so that $N(\dd)^n\leq N(F(x))\leq H_0^d$, and
\[H(x)=\nrm x\,N(\dd)^{-1/d}\geq\nrm x\,H_0^{-1/n}\geq X^{n-1/2}H_0^{-1/n}.\]
By~\eqref{eq:X0}, the right-hand side is larger than $2^{16}$, and it is larger than
$H=\sqrt2(n+1)^2X^2$.

Hence Theorem~\ref{thm:ES} applies: the point~$x$ lies on one of at most $t(n,1/2)$ lines attached to the
root~$Q$. Since $F$ has $n$ roots, $x$ lies on one of at most $c_4(n)=n\,t(n,1/2)$ lines.

It remains to bound the number of our points on each line. Let $\ell$ be one of these lines; we may assume
that $F$ does not vanish on~$\ell$. The integral points of~$\ell$ form a lattice in the $d$-dimensional
real vector space $\ell\otimes_K\Kinf$; let $x_*$ be a shortest non-zero one. Then $F(x_*)$ is a non-zero
element of~$\OK$, so for $x=\lambda x_*\in\ell$ (with $\lambda\in K$) we have
\[\abs{F(x)}=\abs\lambda^n\abs{F(x_*)}\geq\abs\lambda^n.\]
If $\abs{F(x)}\leq H_0$, then $\abs\lambda\leq H_0^{1/n}$. The values of~$\lambda$ attached to distinct
integral points of~$\ell$ are at distance at least~$1$ from each other, since the difference of two
integral points of~$\ell$ has norm at least $\nrm{x_*}$. Hence Lemma~\ref{lem:packing} leaves at most
$(2H_0^{1/n}+1)^d$ such points. Finally, if $F(x)=m$, then $\lambda^n=m/F(x_*)$, and this equation has at
most $n$ solutions~$\lambda$. The proof is complete.
\end{proof}

\begin{remark}
The constant $t(D,\delta)$ is explicit in~\cite[(3.10)]{ES02}. The proof works with $X^{n-1/2}$ replaced
by $X^\vartheta$ for any fixed $\vartheta>2$, since $\vartheta(n-\frac52)>n-2$ for $n\geq3$. Below we only
use that the threshold $X^{n-1/2}$ is smaller than the bound $X^n/(\log X)^n$ of Theorem~\ref{thm:A} for
$X$ large.
\end{remark}

\begin{remark}\label{rem:akhtari}
For $K=\Q$ and irreducible forms, Theorem~\ref{thm:C} also follows from Akhtari's bound for large
solutions, with the explicit constant $c_4(n)=22n$, and $c_4(n)=18n$ if $n\geq5$.

Indeed, let $F\in\Z[x,y]$ be irreducible of degree $n\geq3$, and let $m\geq1$. By
\cite[Theorem~1.7]{Ak15}, the inequality $\abs{F(x,y)}\leq m$ has at most $11n$ primitive solutions with
\[y>Y_A=\bigl(2^{n/(n-2)}\,n^{(2n-1)/(2n-4)}\,m^{1/(n-2)}\,M(F)\bigr)^{n/(n-1)},\]
and at most $9n$ if $n\geq5$; here $M(F)$ is the Mahler measure of $F(t,1)$, and $(x,y)$ and $(-x,-y)$
are identified. We take $m=H_0$. If $H(F)\leq X$, then $M(F)\leq(n+1)X$ as in the proof above, so that
\[Y_A\leq C_AX^{n/(n-1)},\qquad\text{where}\quad
C_A=\bigl(2^{n/(n-2)}\,n^{(2n-1)/(2n-4)}\,H_0^{1/(n-2)}\,(n+1)\bigr)^{n/(n-1)}.\]

Now let $x\in\Z^2$ with $0<\abs{F(x)}\leq H_0$ and $\nrm x\geq X^{n-1/2}$, and write $x=gu$ with $g\geq1$
an integer and $u$ primitive. Then $\abs{F(u)}\geq1$, so that $g^n\leq\abs{F(x)}\leq H_0$ and
$0<\abs{F(u)}\leq H_0$. Further,
\[\sz u\geq\frac{\nrm x}{\sqrt2\,g}\geq\frac{X^{n-1/2}}{\sqrt2\,H_0^{1/n}},\]
and this is larger than~$Y_A$ as soon as $X^{n-1/2-n/(n-1)}>\sqrt2\,H_0^{1/n}C_A$; note that
$n-\frac12-\frac n{n-1}>0$ for $n\geq3$.

If $\abs{u_2}>Y_A$, then $u$ or $-u$ is one of the solutions counted for~$F$. If $\abs{u_1}>Y_A$, then
$(u_2,u_1)$ or $(-u_2,-u_1)$ is one of the solutions counted for the form $F(y,x)$. This form is
irreducible, and it has the same discriminant and the same Mahler measure as~$F$, since $F(1,t)$ is the
reciprocal polynomial of $F(t,1)$. Hence our points lie on at most $22n$ lines through the origin.

Since the proportion of reducible forms in $\Fc_n(X)$ tends to~$0$ as $X\to\infty$, this version of
Theorem~\ref{thm:C} suffices for the proofs of Theorems~\ref{thm:D} and~\ref{thm:E} over~$\Q$. We use
Theorem~\ref{thm:ES} because it covers the imaginary quadratic fields as well; note, however, that its
constant $t(n,1/2)$ is much larger.
\end{remark}

\section{Failures of the integral Hasse principle: proof of Theorem~\ref{thm:D}}\label{sec:D}

We follow Akhtari and Bhargava~\cite{AB19}, whose constructions, like that of Bombieri and
Schmidt~\cite{BS87}, work over~$\OK$. We use prime ideals generated by rational primes, inert in~$K$ when
$d=2$; these prime ideals are principal, whatever the class number.

\begin{lemma}\label{lem:BS}
Let $\p=\pi\OK$ be a principal prime ideal with residue field~$\F_q$, and let $F\in\OK[x,y]$ be a form of
degree $n\geq2$ whose reduction modulo~$\p$ has $n$ distinct roots in $\PP^1(\F_q)$. Fix once and for all
a set $\mathcal R_\p\subset\OK$ of representatives of $\OK/\p$. For each root~$\xi$ put
$\gamma_\xi=\begin{psmallmatrix}\pi&a\\0&1\end{psmallmatrix}$ if $\xi=(a:1)$ with $a\in\mathcal R_\p$ and
$\gamma_\xi=\begin{psmallmatrix}1&0\\0&\pi\end{psmallmatrix}$ if $\xi=(1:0)$, and $G_\xi=(F\circ
\gamma_\xi)/\pi$. Then:
\begin{enumerate}[label=\textup{(\roman*)}]
\item $G_\xi\in\OK[x,y]$, $\disc G_\xi=\pi^{(n-1)(n-2)}\disc F$, and $G_\xi\equiv y^{n-1}(ux+ry)\pmod\p$
with $u\notin\p$ if $\xi=(a:1)$, respectively $G_\xi\equiv x^{n-1}(rx+uy)$ if $\xi=(1:0)$;
\item for every $b\in\OK$ with $v_\p(b)=1$, the maps $x'\mapsto\gamma_\xi x'$ induce a bijection from the
disjoint union over~$\xi$ of $\{x'\in\OK^2:G_\xi(x')=b/\pi\}$ onto $\{x\in\OK^2:F(x)=b\}$;
\item for every prime $\q\neq\p$, $\gamma_\xi\in\GL_2(\mathcal O_\q)$ and $\pi\in\mathcal O_\q^\times$;
\item for every unit $u'\in\mathcal O_\p^\times$, the equation $G_\xi(x)=u'$ has a solution in
$\mathcal O_\p^2$.
\end{enumerate}
\end{lemma}

\begin{proof}
Let us prove~(i). Assume first that $\xi=(a:1)$, and set $f(t)=F(t,1)$. Taylor's formula gives
\[F(ay+\pi x,y)=y^nf(a)+\pi xy^{n-1}f'(a)+\pi^2x^2R(x,y),\qquad R\in\OK[x,y].\]
Since $\xi$ is a simple root, we have $f(a)=\pi r$ with $r\in\OK$, and $u=f'(a)\notin\p$. Hence
$G_\xi=ry^n+uxy^{n-1}+\pi x^2R$. Now assume that $\xi=(1:0)$. Then $a_0\in\p$, $a_1\notin\p$, and
$F(x,\pi y)/\pi\equiv x^{n-1}\bigl((a_0/\pi)x+a_1y\bigr)$. In both cases the formula for the discriminant
follows from the transformation rules of Section~\ref{sec:notation}.

Let us prove~(ii). Let $F(x)=b$. If $x_1,x_2\in\p$, then $v_\p(F(x))\geq n\geq2$, a contradiction. Hence
$x$ defines a point of $\PP^1(\F_q)$. This point is a root of~$F$ modulo~$\p$, because $\p\mid b$, so it is
equal to exactly one root~$\xi$. If $\xi=(a:1)$, then $x_1\equiv ax_2$, and $x=\gamma_\xi x'$ with
$x'=((x_1-ax_2)/\pi,x_2)$. If $\xi=(1:0)$, then $x_2\in\p$ and $x'=(x_1,x_2/\pi)$. In both cases
$G_\xi(x')=b/\pi$. Conversely, if $G_\xi(x')=b/\pi$, then $x=\gamma_\xi x'$ satisfies $F(x)=b$. By the same
argument, $x$ does not have both coordinates in~$\p$, and it reduces to~$\xi$. The two constructions are
mutually inverse.

Item~(iii) is clear, since $\det\gamma_\xi=\pi$. Finally, let us prove~(iv). For $\xi=(a:1)$ we have
$G_\xi(x,1)\equiv ux+r\pmod\p$. Choose $x_0$ with $ux_0+r\equiv u'$. Since
$\partial_xG_\xi(x_0,1)\equiv u\not\equiv0$, Hensel's lemma gives a solution $(x,1)$. The case
$\xi=(1:0)$ is symmetric.
\end{proof}

\begin{corollary}\label{cor:BS}
Let $\p_i=\pi_i\OK$ $(1\leq i\leq k)$ be distinct principal prime ideals with residue fields $\F_{q_i}$,
let $m=\pi_1\cdots\pi_k$, and let $F\in\OK[x,y]$ be a form of degree~$n$ whose reduction modulo each
$\p_i$ has $n$ distinct roots in $\PP^1(\F_{q_i})$. There are $n^k$ forms $G_j=(F\circ\gamma_j)/m$, with
$\gamma_j\in M_2(\OK)$ and $\det\gamma_j=m$, such that:
\begin{enumerate}[label=\textup{(\alph*)}]
\item $\disc G_j\neq0$ if $\disc F\neq0$, and $H(G_j)\leq C\,H(F)$, where $C$ depends only on $n$, the
$\pi_i$ and the sets of representatives~$\mathcal R_{\p_i}$;
\item for every $b\in\OK$ coprime to~$m$,
$\sum_j\#\{x\in\OK^2:G_j(x)=b\}=\#\{x\in\OK^2:F(x)=mb\}$;
\item for every $b$ coprime to~$m$ and every~$j$, the equation $G_j(x)=b$ is soluble in
$\mathcal O_{\p_i}^2$ for all~$i$; for $\q\nmid m$, it is soluble in $\mathcal O_\q^2$ if and only if
$F(x)=mb$ is; and it is soluble in $\Kinf^2$ if and only if $F(x)=mb$ is;
\item the matrices $\gamma_j$ belong to a set, independent of~$F$, with at most
$M=\prod_i(q_i+1)$ elements.
\end{enumerate}
\end{corollary}

\begin{proof}
We apply Lemma~\ref{lem:BS} successively at $\p_1,\dots,\p_k$. By~(iii), the forms obtained after
step~$i$ still have $n$ distinct roots modulo $\p_{i+1},\dots,\p_k$. Moreover
$v_{\p_{i+1}}(mb/(\pi_1\cdots\pi_i))=1$. This allows us to iterate~(ii), and we obtain~(b).

Let us prove~(c) at~$\p_i$. Denote by $G^{(i)}$ the form obtained at step~$i$. By a change of variables
in $\GL_2(\mathcal O_{\p_i})$, the equation $G_j=b$ is equivalent to $G^{(i)}=b\,\pi_{i+1}\cdots\pi_k$. The
right-hand side is a unit at~$\p_i$, so (iv) applies. The other assertions follow from (i) and~(iii), and
from $\gamma_j\in\GL_2(\Kinf)$.
\end{proof}

\begin{proposition}\label{prop:family}
Let $m\in\OK\setminus\{0\}$ and $h\in\OK\setminus\{0\}$, and let $\p_1,\dots,\p_k$ be distinct prime
ideals whose residue fields have at least $n-1$ elements. Let $\Fc^*$ be the set of forms
$F\in\OK[x,y]$ of degree~$n$ such that
\begin{enumerate}[label=\textup{(C\arabic*)}]
\item for each~$i$, the reduction of~$F$ modulo $\p_i$ has $n$ distinct roots in $\PP^1(\OK/\p_i)$;
\item the equation $F(x)=mh$ is soluble in $\Kinf^2$, and in $\mathcal O_\q^2$ for each prime $\q$ not
among the~$\p_i$.
\end{enumerate}
Then the limit
\[\delta=\lim_{X\to\infty}\frac{\#(\Fc^*\cap\Fc_n(X))}{\#\Fc_n(X)}\]
exists, and $\delta>0$. In particular, with $k=0$ and $m=1$, the limit
\[\rho_K(h)=\lim_{X\to\infty}\frac{L_h(X)}{\#\Fc_n(X)}\]
exists, and $\rho_K(h)>0$.
\end{proposition}

\begin{proof}
Note first of all that the conditions are local.

\emph{The conditions at the primes $\p_i$.} At~$\p_i$, condition~(C1) defines an open and closed set of
positive measure in $\mathcal O_{\p_i}^{n+1}$. Its measure is $\binom{q_i+1}{n}(q_i-1)q_i^{-n-1}$.

\emph{The conditions at the other primes.} At every other prime~$\q$, condition~(C2) defines an open and
closed set. This set is closed by compactness of $\mathcal O_\q^2$. It is open for the following reason.
By Euler's identity $x\partial_xF+y\partial_yF=nF$ and since $nmh\neq0$, the gradient of~$F$ does not
vanish at a solution; hence Hensel's lemma provides solutions for all nearby forms. This set has positive
measure, because it contains the forms with $a_1\in\mathcal O_\q^\times$ and
$a_0\equiv mh\pmod{\q^{v_\q(mh)+1}}$: for these forms, Hensel's lemma gives a root of $F(1,y)-mh$.

\emph{The archimedean condition.} The archimedean condition in~(C2) is empty unless $K=\Q$ and $n$ is
even. In this case, it defines the cone~$A$ of real forms taking a value of the sign of~$mh$. Its
complement consists of the semidefinite forms of the opposite sign. The definite forms form an open set,
so the boundary of~$A$ consists of semidefinite forms with a real root. These forms have a multiple root,
so they lie in the hypersurface $\disc F=0$. Hence the boundary of $D^{n+1}\cap A$ has measure zero.
Moreover, $D^{n+1}\cap A$ has positive measure, since it contains the forms whose coefficient
$a_0=F(1,0)$ has the sign of~$mh$.

\emph{A tail estimate.} Let $\mathcal Z\subset\mathbb A^{n+1}_{\OK}$ be the union, over the primes
$p\mid n$, of the images of the finite morphisms $G\mapsto G^p$ from the space of forms of degree $n/p$ to
the space of forms of degree~$n$. It is closed, it contains~$0$, and its codimension in every fibre is
$n(1-1/p)\geq3/2$, hence at least~$2$. Since $cG^p=(c^{1/p}G)^p$ over~$\bar\F_q$, a form over~$\F_q$ lies
in $\mathcal Z(\F_q)$ if and only if it is zero or of the form $cG^p$ with $p\mid n$, $c\in\bar\F_q$ and
$G$ a form over~$\bar\F_q$.

Let $\q$ be a prime not dividing $nmh$, with residue field~$\F_q$, and assume that
$\bar F\notin\mathcal Z(\F_q)$. By Capelli's theorem~\cite[Ch.~VI, Thm.~9.1]{La02}, the polynomial
$z^n-\bar F(t,1)/\overline{mh}$ is then irreducible over $\bar\F_q(t)$; the exceptional case
$-4\bar\F_q(t)^4$ of Capelli's theorem is included in the squares, as $-4$ is a square in~$\bar\F_q$. Hence
the plane curve $\bar F(x,y)=\overline{mh}\,z^n$ is geometrically irreducible. By the Lang--Weil
theorem~\cite{LW54}, there is a constant $A_n$, depending only on~$n$, such that this curve has at least
$q-A_n\sqrt q$ points over~$\F_q$. At most $n$ of them lie at infinity. Hence the curve has an affine
point as soon as $q-A_n\sqrt q>n$. At this point $\partial_x\bar F$ or $\partial_y\bar F$ is non-zero by
Euler's identity, since $\q\nmid nmh$, and Hensel's lemma lifts the point to a solution of $F=mh$. Thus,
outside a finite set of primes, the forms failing~(C2) at~$\q$ have their reduction in
$\mathcal Z(\F_q)$.

\emph{Conclusion.} We now use the sieve of Ekedahl~\cite{Ek91} and of Poonen and Stoll~\cite{PS99}, in the
form given by Bright, Browning and Loughran over number fields. By~\cite[Lemma~3.3]{BBL16}, applied
to~$\mathcal Z$, the sets of forms over~$\mathcal O_\q$ whose reduction avoids $\mathcal Z(\F_q)$ satisfy
the tail condition of~\cite[Proposition~3.2]{BBL16}. Outside a finite set of primes, these sets are
contained in the sets defined by~(C2), so the latter satisfy the tail condition as well. We apply
Proposition~3.2 of~\cite{BBL16} with the archimedean region $D^{n+1}\cap A$ (or $D^{n+1}$ when the
archimedean condition is empty), whose boundary has measure zero, and with the local sets defined by
(C1) and~(C2), which are open and closed. It shows that the limit~$\delta$ exists and is equal to the
product of the local densities. All these densities are positive, and so is~$\delta$.
\end{proof}

\begin{proof}[Proof of Theorem~\ref{thm:D}]
We set $B=n\,c_4(n)$, and we choose an integer~$k$ with $n^k>B$. We choose distinct rational primes
$p_1,\dots,p_k$ that do not divide $nh$, that are inert in~$K$ if $d=2$, and that satisfy $p_i^d+1\geq n$;
there are infinitely many such primes, by Dirichlet's theorem on primes in arithmetic progressions. We set
\[\p_i=p_i\OK,\qquad\pi_i=p_i,\qquad m=p_1\cdots p_k,\]
so that $m>0$ and $h$ is coprime to~$m$. Let $\Fc^*$ be as in Proposition~\ref{prop:family}, with
density $\delta>0$.

Denote by $\mathcal E(X)$ the set of $F\in\Fc_n(X)$ for which the equation $F(x)=mh$ has a solution with
$\sz x\leq X^{n-1/2}$. We claim that
\begin{equation}\label{eq:EX}
\frac{\#\mathcal E(X)}{\#\Fc_n(X)}\longrightarrow0\qquad(X\to\infty).
\end{equation}
Indeed, let $F(x)=mh$, and set $\dd=x_1\OK+x_2\OK$. Then $\dd^n$ divides $mh\OK$. Since
$v_{\p_i}(mh)=1$ for every~$i$, the ideal~$\dd$ is prime to each~$\p_i$, so $\dd^n$ divides $h\OK$. Under
$\st$, we have $\dd=g\OK$ for one of the generators~$g$ of Lemma~\ref{lem:decomp}, so $x=gu$ with $u$
primitive and $F(u)=mh/g^n$. Now Remark~\ref{rem:primitive}, applied to each of the $\tau_n(h)$ values
$mh/g^n$ with $Y=X^{n-1/2}$, shows that
\[\#\mathcal E(X)\leq\tau_n(h)\Bigl(c_1'X^{dn}+c_2'+c_3'X^{d(n+1/2)}\bigl(1+d(n-\tfrac12)\log X\bigr)^{n-1}\Bigr),\]
where $c_1'$, $c_2'$ and $c_3'$ depend only on $n$, $K$, $m$ and~$h$. By~\eqref{eq:NKlower}, this
proves~\eqref{eq:EX}.

By~\eqref{eq:EX} and Proposition~\ref{prop:family}, there is $X_1\geq X_0(n,\abs{mh})$ such that
\begin{equation}\label{eq:FstarE}
\#\bigl((\Fc^*\cap\Fc_n(X))\setminus\mathcal E(X)\bigr)\geq\frac\delta2\,\#\Fc_n(X)\qquad(X\geq X_1).
\end{equation}

Now let $X\geq X_1$, and let $F\in\Fc^*\cap\Fc_n(X)$ with $F\notin\mathcal E(X)$. Note that $\disc F\neq0$
by~(C1). Every solution of $F(x)=mh$ satisfies $\nrm x\geq\sz x>X^{n-1/2}$. Hence, by Theorem~\ref{thm:C}
with $H_0=\abs{mh}$, the equation $F(x)=mh$ has at most $B<n^k$ solutions. Let $G_1,\dots,G_{n^k}$ be the
forms of Corollary~\ref{cor:BS}. By item~(b) of this corollary with $b=h$, at least one of the equations
$G_j(x)=h$ has no solution in~$\OK^2$. By~(c) and~(C2), this equation is soluble in $\Kinf^2$ and in
$\mathcal O_\q^2$ for every prime~$\q$. Moreover $H(G_j)\leq CX$.

Finally, a form~$G$ arises from at most $M$ pairs $(F,j)$, since $F=m\,G\circ\gamma_j^{-1}$. Let $T\geq
CX_1$. Applying the above to $X=T/C$ and using~\eqref{eq:FstarE}, we see that the number of
$G\in\Fc_n(T)$ such that $G(x)=h$ is everywhere locally soluble but insoluble in~$\OK^2$ is at least
\[\frac1M\#\bigl((\Fc^*\cap\Fc_n(T/C))\setminus\mathcal E(T/C)\bigr)\geq\frac{\delta}{2M}\,
\#\Fc_n(T/C).\]
By~\eqref{eq:NK}, the ratio $\#\Fc_n(T/C)/\#\Fc_n(T)$ tends to $C^{-d(n+1)}$ as $T\to\infty$. Hence
\[\liminf_{T\to\infty}\frac{\#\mathcal B_h(T)}{\#\Fc_n(T)}\geq\frac{\delta}{2M\,C^{d(n+1)}}>0.\qedhere\]
\end{proof}

\section{The \texorpdfstring{$100\%$}{100\%} conjecture}\label{sec:E}

In this section we prove Theorem~\ref{thm:E} and Corollary~\ref{cor:F}. We start with a lower bound for
the density $\rho_K(h)$ of Proposition~\ref{prop:family}.

\begin{lemma}\label{lem:rho}
There is a constant $c_7(n,K)>0$ such that $\rho_K(h)\geq c_7(n,K)\,(2/9)^{\omega(h)}$ for every
$h\in\OK\setminus\{0\}$. Moreover, for every $\varepsilon>0$ there is a constant
$c_8(n,K,\varepsilon)>0$ such that $\rho_K(h)\geq c_8(n,K,\varepsilon)\,N(h)^{-\varepsilon}$ for every
$h\in\OK\setminus\{0\}$.
\end{lemma}

\begin{proof}
By Proposition~\ref{prop:family} and its proof, we have
\[\rho_K(h)=\rho_\infty(h)\prod_\q\rho_\q(h).\]
Here $\rho_\q(h)$ is the measure of the set of forms~$F$ over~$\mathcal O_\q$ for which $F(x)=h$ is soluble
in~$\mathcal O_\q^2$, and $\rho_\infty(h)$ is the proportion of $D^{n+1}$ occupied by the forms for which
$F(x)=h$ is soluble in~$\Kinf^2$. Note that $\rho_\infty(h)=1$ unless $K=\Q$ and $n$ is even; in this case
$\rho_\infty(h)>0$ depends only on the sign of~$h$. We write $q=N(\q)$, and we bound $\rho_\q(h)$ in three
ways.

(i) For every~$\q$ we have $\rho_\q(h)\geq(q-1)/q^2$. Indeed, if $a_0\equiv h\pmod\q$ and
$a_1\in\mathcal O_\q^\times$, then $0$ is a simple root of $F(1,t)-h$ modulo~$\q$, and Hensel's lemma gives
a solution.

(ii) If $\q\mid h$, then $\rho_\q(h)\geq2/9$. Indeed, assume that $\bar F$ has a simple root
$\xi\in\PP^1(\F_q)$. Since $\q\mid h$, the polynomial $F(t,1)-h$ (if $\xi=(a:1)$) or $F(1,t)-h$ (if
$\xi=(1:0)$) has a simple root modulo~$\q$, and Hensel's lemma gives a solution. Denote by $E_\xi$ the
event that $\xi$ is a simple root of~$\bar F$. By invariance under $\GL_2(\F_q)$,
\[\Pr(E_\xi)=\Pr(E_{(1:0)})=\Pr(a_0\in\q,\ a_1\notin\q)=\frac{q-1}{q^2}.\]
Further, $\Pr(E_\xi\cap E_{\xi'})\leq q^{-2}$ for $\xi\neq\xi'$, since $\bar F$ is then divisible by a
fixed quadratic form. For $q\geq3$, the Bonferroni inequality gives
\[\Pr\Bigl(\bigcup_\xi E_\xi\Bigr)\geq\frac{(q+1)(q-1)}{q^2}-\binom{q+1}2\frac1{q^2}
=\frac{(q+1)(q-2)}{2q^2}\geq\frac29,\]
and for $q=2$ we have $\Pr(E_{(1:0)})=1/4$.

(iii) If $\q\nmid nh$ and $q\geq Q_0(n)$, then $\rho_\q(h)\geq1-n\,q^{-2}$. Indeed, by the proof of
Proposition~\ref{prop:family} with $m=1$, a form failing (C2) at~$\q$ has its reduction
in~$\mathcal Z(\F_q)$ once $q$ is larger than a bound depending only on~$n$. A non-zero form over~$\F_q$ of
the form $cG^p$ can be written as $c'G'^p$ with $c'\in\F_q^\times$ and $G'$ a form over~$\F_q$: normalise~$G$
so that its first non-zero coefficient is~$1$, and note that this normalisation is preserved by
$\mathrm{Gal}(\bar\F_q/\F_q)$. Hence
\[\#\mathcal Z(\F_q)\leq1+\sum_{p\mid n}q^{n/p+1},\]
and the measure of the set of forms failing~(C2) at~$\q$ is at most
$q^{-n-1}+\sum_{p\mid n}q^{-n(1-1/p)}\leq n\,q^{-2}$.

Now choose $Q_0(n)>\sqrt n$. We bound $\rho_\q(h)$ by~(ii) when $\q\mid h$, by~(iii) when $\q\nmid nh$ and
$q\geq Q_0(n)$, and by~(i) for the remaining primes, which lie in a finite set depending only on $n$
and~$K$. We obtain the first assertion with
\[c_7(n,K)=\rho_\infty^-\prod_{q<Q_0(n)\text{ or }\q\mid n}\frac{q-1}{q^2}\
\prod_{q\geq Q_0(n)}\bigl(1-n\,q^{-2}\bigr)>0,\qquad\rho_\infty^-=\min\bigl(\rho_\infty(1),\rho_\infty(-1)\bigr).\]

For the second assertion, let $\varepsilon>0$, set $t_\varepsilon=(9/2)^{1/\varepsilon}$, and denote by
$\pi_K(t_\varepsilon)$ the number of prime ideals of norm less than~$t_\varepsilon$. If $\q$ is a prime
ideal with $N(\q)\geq t_\varepsilon$, then $2/9\geq N(\q)^{-\varepsilon}$. Hence
\[\Bigl(\frac29\Bigr)^{\omega(h)}\geq\Bigl(\frac29\Bigr)^{\pi_K(t_\varepsilon)}\prod_{\q\mid h}N(\q)^{-\varepsilon}
\geq\Bigl(\frac29\Bigr)^{\pi_K(t_\varepsilon)}N(h)^{-\varepsilon},\]
and the second assertion holds with $c_8(n,K,\varepsilon)=c_7(n,K)\,(2/9)^{\pi_K(t_\varepsilon)}$.
\end{proof}

\begin{proof}[Proof of Theorem~\ref{thm:E}]
Let $H_0\geq1$. For $h\in\Hc(H_0)$, every form~$F$ counted by $N_h(X)$ satisfies at least one of the
following conditions:
\begin{enumerate}[label=\textup{(\alph*)}]
\item $\disc F=0$;
\item the equation $F(x)=h$ has a solution of size at most $X^{n-1/2}$;
\item $\disc F\neq0$, and the equation $F(x)=h$ has a solution~$x$ with $\nrm x\geq\sz x>X^{n-1/2}$.
\end{enumerate}
We only need an upper bound, so it does not matter that these cases overlap. By~\eqref{eq:disczero}, the
proportion of the forms satisfying~(a) in~$\Fc_n(X)$ tends to~$0$ as $X\to\infty$. By
Theorem~\ref{thm:A}, applied to each $h\in\Hc(H_0)$ with $Y=X^{n-1/2}$ (here we use $h_K=1$), the same
holds for the forms satisfying~(b). Since $\Hc(H_0)$ is finite, it follows that the number of pairs
$(h,F)$ with $h\in\Hc(H_0)$ and $F$ counted by $N_h(X)$ and satisfying (a) or~(b), divided by
$\#\Fc_n(X)$, tends to~$0$ as $X\to\infty$.

Now consider the condition~(c), and let $X\geq X_0(n,H_0)$. By Theorem~\ref{thm:C}, a form~$F$ with
$\disc F\neq0$ has at most $c_4(n)(2H_0^{1/n}+1)^d$ points $x\in\OK^2$ with $0<\abs{F(x)}\leq H_0$ and
$\nrm x\geq X^{n-1/2}$. Each such point gives a single value $h=F(x)$. Hence the number of pairs $(h,F)$
with $h\in\Hc(H_0)$ and $F$ satisfying~(c) is at most $c_4(n)(2H_0^{1/n}+1)^d\,\#\Fc_n(X)$. Together with
the previous paragraph, this gives
\[\limsup_{X\to\infty}\sum_{h\in\Hc(H_0)}\frac{N_h(X)}{\#\Fc_n(X)}\leq c_4(n)(2H_0^{1/n}+1)^d,\]
which is the first inequality of Theorem~\ref{thm:E}.

For the second inequality we need a lower bound for $\#\Hc(H_0)$. We have $\#\Hc(H_0)=N_K(H_0)-1$, and
$N_K(H_0)\geq3$, because $\OK$ contains~$0$ and at least two units. Hence, by~\eqref{eq:NKlower},
\[\#\Hc(H_0)\geq\frac23\,N_K(H_0)\geq\frac23\,b_K\,H_0^d.\]
Since $2H_0^{1/n}+1\leq3H_0^{1/n}$, we obtain the first assertion with
$c_5(n,K)=3^{d+1}c_4(n)/(2b_K)$.

Now let us prove the second assertion. Let $\varepsilon>0$. Since $\Hc(H_0)$ is finite,
Proposition~\ref{prop:family} gives $L_h(X)\geq\frac12\rho_K(h)\#\Fc_n(X)$ for all $h\in\Hc(H_0)$, as soon
as $X$ is larger than a bound depending on $n$, $K$ and~$H_0$. For $h\in\Hc(H_0)$ we have
$N(h)\leq H_0^d$, so Lemma~\ref{lem:rho}, applied with $\varepsilon/d$ instead of~$\varepsilon$, gives
\[\rho_K(h)\geq c_8(n,K,\varepsilon/d)\,H_0^{-\varepsilon}.\]
Hence
\[\limsup_{X\to\infty}\frac1{\#\Hc(H_0)}\sum_{h\in\Hc(H_0)}\frac{N_h(X)}{L_h(X)}\leq
\frac{2H_0^{\varepsilon}}{c_8(n,K,\varepsilon/d)}\,c_5(n,K)\,H_0^{d/n-d},\]
which is the second assertion with $c_6(n,K,\varepsilon)=2c_5(n,K)/c_8(n,K,\varepsilon/d)$.

Finally, let $\eta>0$. For every finite set of~$h$, the sum of the lower limits is at most the lower limit
of the sum. Hence, by the second assertion,
\[\sum_{h\in\Hc(H_0)}\liminf_{X\to\infty}\frac{N_h(X)}{L_h(X)}\leq
c_6(n,K,\varepsilon)\,\#\Hc(H_0)\,H_0^{d/n-d+\varepsilon}.\]
Take $\varepsilon=(d-d/n)/2$. Then the number of $h\in\Hc(H_0)$ such that
$\liminf_XN_h(X)/L_h(X)>\eta$ is at most $\eta^{-1}c_6(n,K,\varepsilon)\,\#\Hc(H_0)\,H_0^{-\varepsilon}$.
Its ratio to $\#\Hc(H_0)$ tends to~$0$ as $H_0\to\infty$, and this is what we wanted to prove.
\end{proof}

Note that the proof gives slightly more. Let $\eta>0$. For $X$ larger than a bound depending on $n$, $K$,
$H_0$ and~$\eta$, at most $2\eta^{-1}c_4(n)(2H_0^{1/n}+1)^d$ elements $h\in\Hc(H_0)$ satisfy
$N_h(X)>\eta\,\#\Fc_n(X)$. However, this exceptional set may depend on~$X$, and we do not know whether the
set of~$h$ with $\limsup_XN_h(X)/\#\Fc_n(X)>\eta$ has natural density zero.

\begin{proof}[Proof of Corollary~\ref{cor:F}]
Let $x\in\OK^2$ satisfy $F(x)=h$ and $\nrm x\geq X^{n-1/2}$, and write $x=gu$ as in Lemma~\ref{lem:decomp}.
Since $\abs g\leq\abs h$, we have
\[\sz u\geq\frac{\nrm x}{\sqrt2\,\abs g}\geq\frac{X^{n-1/2}}{\sqrt2\,\abs h},\]
and this is larger than $2nX$ as soon as $X^{n-3/2}>2\sqrt2\,n\abs h$. For such~$X$,
Lemma~\ref{lem:lattice} shows that at most one $F\in\Fc_n(X)$ satisfies $F(x)=h$. Hence
\[N_h(X)\leq N_h(X;X^{n-1/2})+\#\{F\in\Fc_n(X):\ \disc F=0\}+P_h(X).\]
By Theorem~\ref{thm:A} and~\eqref{eq:disczero}, the first two terms divided by $\#\Fc_n(X)$ tend to~$0$.
By~\eqref{eq:NK}, the ratio $\#\Fc_n(X)/X^{d(n+1)}$ tends to a positive limit. Hence, if
$P_h(X)/X^{d(n+1)}\to0$, then Conjecture~\ref{conj:100} holds for~$h$.

Conversely, assign to each point counted by $P_h(X)$ a form $F\in\Fc_n(X)$ with $\disc F\neq0$ of which it
is a solution. Such a form represents~$h$, and for $X\geq X_0(n,\abs h)$ it has at most $n\,c_4(n)$
solutions of norm at least $X^{n-1/2}$ by Theorem~\ref{thm:C}. Hence $P_h(X)\leq n\,c_4(n)N_h(X)$, and
Conjecture~\ref{conj:100} for~$h$ implies that $P_h(X)/X^{d(n+1)}\to0$.
\end{proof}

\subsection{Heuristics and what is missing}\label{sec:heuristic}
Combining Theorem~\ref{thm:B} with the expectation that the large solutions contribute little, one is led
to the following refined form of Conjecture~\ref{conj:100}.

\begin{conjecture}\label{conj:refined}
Assume $\st$ and $n\geq3$. Then $X^{-dn}N_h(X)\to e_n^{-1}\tau_n(h)\,\kappa_{n,K}$ as $X\to\infty$.
\end{conjecture}

By Theorem~\ref{thm:B}, this conjecture is equivalent to the following statement: the number of forms of
height at most~$X$ that represent~$h$, but do not represent it by a solution of size at most
$X^{n-1}/(\log X)^n$, divided by $X^{dn}$, tends to~$0$ as $X\to\infty$.

For $K=\Q$, Marques asks in~\cite[Remark~3.1]{Ma25} whether $X$ times the proportion of forms
representing~$h$ tends to a constant $c_n(h)$. Conjecture~\ref{conj:refined} reduces this question to
the contribution of the large solutions, and it identifies the expected constant:
$c_n(h)=\tau_n(h)C_{n,\Q}/e_n$.

For cubic forms and $h=1$, Conjecture~\ref{conj:refined} predicts that $X^d$ times the proportion of
soluble equations among the everywhere locally soluble ones tends to $C_{3,K}/(e_3\rho_K(1))$. By
Tables~\ref{tab:rho} and~\ref{tab:CK}, this limit is equal to $6.56$ for~$\Q$, to $8.32$ for $\Q(i)$ and to
$5.86$ for $\Q(\sqrt{-3})$, the values being rounded to two decimals. Table~\ref{tab:Zdata} compares the
prediction for~$\Q$ with numerical data.

Let us explain why $P_h(X)$ should be small. Fix a primitive pair~$u$ with $\abs{u_2}=\sz u=R>2nX$. By
Lemma~\ref{lem:lattice}, at most one form of height at most~$X$ satisfies $F(u)=h'$. Reduce this equation
modulo $u_2,u_2^2,\dots,u_2^n$. We see that $u$ determines the classes of $a_0,a_1,\dots,a_{n-1}$
modulo~$u_2$, one after the other. Moreover, each class modulo~$u_2$ contains at most one element of
absolute value at most~$X$, since $R>2X$.

Assume that these $n$ classes behave like independent random variables, uniformly distributed in
$\OK/u_2\OK$. Then each of them contains an element of absolute value at most~$X$ with probability at most
$N_K(X)/N(u_2)\leq(3X/R)^d$. By the counting remark of Section~\ref{sec:A}, there are at most
$B_d(2R)^{2d}$ primitive pairs~$u$ with $R<\sz u\leq2R$. Hence the expected number of these pairs which
carry a form is at most
\[B_d(2R)^{2d}\Bigl(\frac{3X}R\Bigr)^{dn}=2^{2d}3^{dn}B_d\,X^{dn}R^{-d(n-2)}.\]
Summing over $R=2^jX^{n-1/2}$ with $j\geq0$, we would obtain $P_h(X)\leq C\,X^{dn-d(n-2)(n-1/2)}$, where $C$
depends only on $n$, $K$ and~$h$. The proof of Theorem~\ref{thm:A} uses only the first of these $n$
conditions.

Assume moreover that $R>4X\abs h$ and that $F$ is not a multiple of~$x^n$. Then $\abs{u_1}>R/(4X)$.
Indeed, assume the contrary, and let $j\geq1$ be the largest index with $a_j\neq0$. Then $u_1\neq0$, and
\[\abs{F(u)}\geq\abs{u_1}^{n-j}\Bigl(R^j-\sum_{i<j}X\abs{u_1}^{j-i}R^i\Bigr)\geq\frac23R^j>\abs{h'},\]
a contradiction. Hence the two congruences
\[a_0\equiv h'u_1^{-n}\pmod{u_2},\qquad a_n\equiv h'u_2^{-n}\pmod{u_1}\]
are both available. Assume that, as $u$ runs over a box in $\OK^2$, the two classes on the right-hand
sides are jointly equidistributed. Then the count in the proof of Theorem~\ref{thm:A} would gain a further
factor $N_K(X)/N(u_1)\leq(12X^2/R)^d$. However, this alone does not make the sum over the dyadic ranges
of~$R$ converge, and one needs at least a third condition. In fact, a hypothesis much weaker than
equidistribution would suffice, as the following proposition shows.

\begin{proposition}\label{prop:hyp}
Assume $\st$. Suppose that there are constants $\eta>0$ and $C>0$ such that, for each of the values
$h'=h/g^n$ of Lemma~\ref{lem:decomp} and all $R\geq X\geq1$, the number of primitive pairs~$u$ with
$R<\sz u\leq2R$ for which some $F\in\Fc_n(X)$ satisfies $F(u)=h'$ is at most $C\,X^{d(n+1)}(X/R)^\eta$.
Then Conjecture~\ref{conj:100} holds for~$h$.
\end{proposition}

\begin{proof}
Set $Y=X\log X$, and assume that $\log X>2n\abs h$. Then $Y/\abs h>2nX$.

By Lemma~\ref{lem:decomp}, a solution of size larger than~$Y$ is of the form $gu$, where $u$ is primitive
of size larger than $Y/\abs g\geq Y/\abs h$ and $F(u)=h/g^n$. Since $Y/\abs h>2nX$, such a pair~$u$
carries at most one form by Lemma~\ref{lem:lattice}. Summing the hypothesis over $R=2^jY/\abs h$ with
$j\geq0$, we see that the number of forms having such a solution is at most
\[\tau_n(h)\sum_{j\geq0}C\,X^{d(n+1)}\Bigl(\frac{X\abs h}{2^jY}\Bigr)^\eta
=\frac{\tau_n(h)\,C}{1-2^{-\eta}}\Bigl(\frac{\abs h}{\log X}\Bigr)^\eta X^{d(n+1)}.\]
Divided by $\#\Fc_n(X)$, this tends to~$0$ by~\eqref{eq:NKlower}. Finally, by Theorem~\ref{thm:A}, the
proportion of the forms with a solution of size at most $Y=X\log X$ also tends to~$0$.
\end{proof}

We see three possible approaches.
\begin{itemize}
\item The first one is the joint equidistribution of the classes $h'u_1^{-n}\bmod u_2$ and
$h'u_2^{-n}\bmod u_1$ as $u$ runs over a box. This is a problem of ``modular hyperbola'' type, for which
exponential sums and Weil's bound are the natural tools. Over~$\Z$, the relation
$u_1\bar u_1+u_2\bar u_2\equiv1\pmod{u_1u_2}$ between the inverse $\bar u_1$ of $u_1$ modulo~$u_2$ and the
inverse $\bar u_2$ of $u_2$ modulo~$u_1$ may help.
\item The second one is the abc conjecture, as in~\cite{DM15}.
\item The third one is the Diophantine point of view of Section~\ref{sec:C}: a solution of size $R>2nX$
gives a very good approximation to a root of $F(t,1)$ or $F(1,t)$. Theorem~\ref{thm:C} bounds the number
of such approximations for each form. To prove Conjecture~\ref{conj:100}, one would have to count the forms
of height at most~$X$ that admit one.
\end{itemize}

\section{Numerical data}\label{sec:numerics}

In this section we give numerical data for cubic forms. The scripts are available from the author(s).

\subsection{Local solubility of cubic Thue equations}
For cubic forms, the local densities of Proposition~\ref{prop:family} can be computed exactly. Since $n=3$
is odd, the archimedean condition is empty, also for $K=\Q$.

\begin{proposition}\label{prop:cubic}
Let $\p$ be a prime of~$\OK$ above~$p$, with residue field~$\F_q$, let $F\in\mathcal O_\p[x,y]$ be a cubic
form with reduction~$\bar F$, and let $h\in\mathcal O_\p^\times$.
\begin{enumerate}[label=\textup{(\alph*)}]
\item If $p\neq3$, then $F(x)=h$ is soluble in $\mathcal O_\p^2$ if and only if $\bar F$ represents
$\bar h$ over~$\F_q$. This holds if and only if: $\bar F\neq0$, when $q\equiv2\pmod3$ and $q\geq5$;
$\bar F\notin\{0,xy(x+y)\}$, when $q=2$; $\bar F\neq0$ and $\bar F$ is not of the form $cL^3$ with $L$
linear and $c/\bar h$ not a cube, when $q\equiv1\pmod3$ and $q\geq13$.
\item If $p=3$, then $F(x)=h$ is soluble in $\mathcal O_\p^2$ if and only if $F(x)\equiv h\pmod{9\mathcal
O_\p}$ is soluble.
\end{enumerate}
\end{proposition}

\begin{proof}
Let us prove~(a). A solution reduces to a representation of~$\bar h$. Conversely, assume that
$\bar F(x_0)=\bar h$. Euler's identity $x\partial_xF+y\partial_yF=3F$ shows that the gradient of~$F$
at~$x_0$ is non-zero modulo~$\p$, and Hensel's lemma applies.

It remains to determine when $\bar F$ represents~$\bar h$. The non-zero values of~$\bar F$ form a union of
cosets of $\F_q^{\times3}$.
\begin{itemize}
\item If $q\equiv2\pmod3$, cubing is bijective on $\F_q^\times$, so it suffices that $\bar F$ takes a
non-zero value. A non-zero cubic form vanishes at no more than three of the $q+1$ points of
$\PP^1(\F_q)$. For $q=2$, the only non-zero form vanishing at the three points is $xy(x+y)$.
\item If $q\equiv1\pmod3$, a form $cL_1^2L_2$ with $L_1,L_2$ independent represents every element
of~$\F_q$, and a form $cL^3$ represents exactly the elements of $c\F_q^{\times3}$. If $\bar F$ is
squarefree, the cubic curve $\bar F(x,y)=\bar hz^3$ is smooth, and it has at least $q+1-2\sqrt q$ points
over~$\F_q$, of which at most three are at infinity. Hence it has an affine point as soon as $q\geq8$.
\end{itemize}

Now let us prove~(b). We first show that the group $1+9\mathcal O_\p$ consists of cubes. If $3$ is
unramified, then $(1+3^kz)^3\equiv1+3^{k+1}z\pmod{3^{k+2}}$ for $k\geq1$. If $3$ is ramified with
uniformiser~$\varpi$, then $(1+\varpi^kz)^3\equiv1+3\varpi^kz\pmod{\varpi^{k+3}}$ for $k\geq2$. In both
cases, successive approximation shows that cubing maps $1+3\mathcal O_\p$, respectively
$1+\varpi^2\mathcal O_\p$, onto $1+9\mathcal O_\p$. Now assume that $F(x_0)\equiv h\pmod 9$. Then
$F(x_0)/h=\lambda^3$ with $\lambda\in\mathcal O_\p^\times$, and $x_0/\lambda$ is a solution.
\end{proof}

It follows from Proposition~\ref{prop:cubic} that the local density~$\rho_\p$, that is, the measure of the
set of cubic forms over $\mathcal O_\p$ for which $F=h$ is soluble in~$\mathcal O_\p^2$, does not depend on
the unit~$h$. For $p\neq3$, we have
\[\rho_\p=\begin{cases}1-q^{-4}&\text{if }q\equiv2\pmod3\text{ and }q\geq5,\\[2pt]
1-q^{-4}-\frac23(q^2-1)q^{-4}&\text{if }q\equiv1\pmod3\text{ and }q\geq13,\end{cases}\]
and an exhaustive computation gives $\rho_\p=7/8$, $195/256$ and $2256/2401$ for $q=2$, $4$ and~$7$. For
$p=3$, an enumeration of the lifts modulo~$9$ gives
\[\rho_\p=\begin{cases}1952/2187&\text{if }\mathcal O_\p=\Z_3,\\[2pt]
42\,862\,880/43\,046\,721&\text{if $3$ is inert in~$K$},\\[2pt]
12\,378\,248/14\,348\,907&\text{if }\mathcal O_\p\simeq\Z_3[\zeta_3].\end{cases}\]
We also checked these values by a direct $\p$-adic computation which does not use
Proposition~\ref{prop:cubic}.

Table~\ref{tab:rho} gives $\rho_K(1)=\prod_\p\rho_\p$ for $K=\Q$ and for the nine imaginary quadratic
fields of class number one. We computed the product of the exact local factors at the primes above
$p<10^7$. For $p\geq11$, each local factor at a prime above~$p$ is at least $1-p^{-2}$, and there are at
most two primes above~$p$. Hence the product of the factors at the primes above $p>10^7$ lies between
$1-2\cdot10^{-7}$ and~$1$, and it does not change the five decimals given in Table~\ref{tab:rho}.

\begin{table}[ht]
\centering\small
\begin{tabular}{@{}lllll@{}}
\toprule
$K$ & factor at $2$ & factor at $3$ & factor at $7$ & $\rho_K(1)$ \\
\midrule
$\Q$              & $0.8750$             & $0.8925$             & $0.9396$             & $0.72633$ \\
$\Q(i)$           & $0.8750$ (ramified)  & $0.9957$ (inert)     & $0.9997$ (inert)     & $0.85942$ \\
$\Q(\sqrt{-2})$   & $0.8750$ (ramified)  & $0.7966$ (split)     & $0.9997$ (inert)     & $0.69216$ \\
$\Q(\sqrt{-3})$   & $0.7617$ (inert)     & $0.8627$ (ramified)  & $0.8829$ (split)     & $0.56964$ \\
$\Q(\sqrt{-7})$   & $0.7656$ (split)     & $0.9957$ (inert)     & $0.9396$ (ramified)  & $0.71345$ \\
$\Q(\sqrt{-11})$  & $0.7617$ (inert)     & $0.7966$ (split)     & $0.9997$ (inert)     & $0.60263$ \\
$\Q(\sqrt{-19})$  & $0.7617$ (inert)     & $0.9957$ (inert)     & $0.8829$ (split)     & $0.66494$ \\
$\Q(\sqrt{-43})$  & $0.7617$ (inert)     & $0.9957$ (inert)     & $0.9997$ (inert)     & $0.74902$ \\
$\Q(\sqrt{-67})$  & $0.7617$ (inert)     & $0.9957$ (inert)     & $0.9997$ (inert)     & $0.75298$ \\
$\Q(\sqrt{-163})$ & $0.7617$ (inert)     & $0.9957$ (inert)     & $0.9997$ (inert)     & $0.75620$ \\
\bottomrule
\end{tabular}
\caption{The proportion $\rho_K(1)$ of cubic forms over~$\OK$, ordered by height, for which $F(x,y)=1$
is everywhere locally soluble, with the local factors at $2$, $3$ and~$7$ (product over the primes above
$p$).}
\label{tab:rho}
\end{table}

\subsection{The constants of Theorem~\ref{thm:B} for cubic forms}\label{sec:constants}
For $K=\Q$ the numbers $\varphi_u(0)$ are rational. We computed them exactly for all primitive pairs~$u$
of size at most~$160$. By the case $n=3$ in Section~\ref{sec:B}, we have
$\varphi_u(0)\leq r^{-3}/2$ if $\sz u=r$, and there are at most $8r$ primitive pairs of size~$r$. Hence the
sum over the primitive pairs of size larger than~$160$ is at most $4\sum_{r>160}r^{-2}<4/160$, and
\[4.75329<C_{3,\Q}<4.77830.\]
Extrapolating the partial sums linearly in~$1/R$, where $R$ is the bound for the size, we obtain the value
$C_{3,\Q}=4.7675$, which we use below.

For $d=2$ we computed the function~$\gamma_K$ by numerical integration. We then summed the series
$\sum_{x\neq0}\varphi_x(0)$ over the pairs~$x$ with $\max(N(x_1),N(x_2))\leq A$, and we extrapolated
linearly in~$1/A$. Table~\ref{tab:CK} gives the resulting constants. Since they are obtained by
extrapolation, their last digit is not certified.

\begin{table}[ht]
\centering\small
\begin{tabular}{@{}lrrrrr@{}}
\toprule
$K$ & $\covol(\OK)$ & $\zeta_K(3)$ & $C_{3,K}$ & $e_3$ & $C_{3,K}/(e_3\rho_K(1))$ \\
\midrule
$\Q$              & $1.0000$ & $1.20206$ & $4.7675$  & $1$ & $6.56$ \\
$\Q(i)$           & $1.0000$ & $1.16473$ & $7.1496$  & $1$ & $8.32$ \\
$\Q(\sqrt{-2})$   & $1.4142$ & $1.23538$ & $4.0673$  & $1$ & $5.88$ \\
$\Q(\sqrt{-3})$   & $0.8660$ & $1.06265$ & $10.0088$ & $3$ & $5.86$ \\
$\Q(\sqrt{-7})$   & $1.3229$ & $1.31426$ & $4.0660$  & $1$ & $5.70$ \\
$\Q(\sqrt{-11})$  & $1.6583$ & $1.11448$ & $4.1377$  & $1$ & $6.87$ \\
$\Q(\sqrt{-19})$  & $2.1794$ & $1.04218$ & $4.6430$  & $1$ & $6.98$ \\
$\Q(\sqrt{-43})$  & $3.2787$ & $1.02057$ & $6.4095$  & $1$ & $8.56$ \\
$\Q(\sqrt{-67})$  & $4.0927$ & $1.01841$ & $7.8879$  & $1$ & $10.48$ \\
$\Q(\sqrt{-163})$ & $6.3836$ & $1.01746$ & $12.1970$ & $1$ & $16.13$ \\
\bottomrule
\end{tabular}
\caption{The constant $C_{3,K}=\covol(\OK)\sum_u\varphi_u(0)$ of Theorem~\ref{thm:B} for cubic forms,
obtained by extrapolation (Section~\ref{sec:constants}). By Theorem~\ref{thm:B}, $X^d$ times the proportion
of cubic forms of height at most~$X$ representing~$1$ by a solution of size at most $Y(X)$ tends to
$C_{3,K}/e_3$. The last column is the conjectural limit of $X^d$ times the proportion of soluble
equations among the everywhere locally soluble equations $F(x,y)=1$.}
\label{tab:CK}
\end{table}

\subsection{Forms taking a given value at a point}
For $\OK=\Z$ and $\OK=\Z[i]$, we computed exactly the number of cubic forms of height at most~$X$ with
$F(u)=1$, for the pairs~$u$ of Tables~\ref{tab:slicesZ} and~\ref{tab:slices}. Over~$\Z$ we enumerated the
forms. Over~$\Z[i]$ we used convolutions of the distributions of the products $a_iw_i(u)$. The tables
compare these numbers with $\nu_K(u)X^{dn}$, in accordance with Lemma~\ref{lem:slice}.

\begin{table}[ht]
\centering\small
\begin{tabular}{@{}lrrrr@{}}
\toprule
$u$ & $\nu_\Q(u)$ & $X=20$ & $X=40$ & $X=80$ \\
\midrule
$(1,0)$ & $8$       & $8.61513$ & $8.30377$ & $8.15094$ \\
$(1,1)$ & $16/3$    & $5.74000$ & $5.53500$ & $5.43375$ \\
$(2,1)$ & $1$       & $1.05062$ & $1.02516$ & $1.01254$ \\
$(3,2)$ & $0.28679$ & $0.31375$ & $0.29673$ & $0.29350$ \\
\bottomrule
\end{tabular}
\caption{$\OK=\Z$, $n=3$: exact values of $X^{-3}\#\{F\in\Fc_3(X):F(u)=1\}$ compared with
$\nu_\Q(u)=16\,\varphi_u(0)$ (Lemma~\ref{lem:slice}).}
\label{tab:slicesZ}
\end{table}

\begin{table}[ht]
\centering\small
\begin{tabular}{@{}lrrrrr@{}}
\toprule
$u$ & $\nu_K(u)$ & $X=10$ & $X=20$ & $X=40$ & $X=80$ \\
\midrule
$(1,0)$       & $31.00628$ & $31.85501$ & $31.03315$ & $30.97763$ & $30.88987$ \\
$(1,1)$       & $14.25112$ & $14.56542$ & $14.24622$ & $14.23392$ & $14.19659$ \\
$(1+i,1)$     & $3.52242$  & $3.55803$  & $3.50025$  & $3.50760$  & $3.50630$ \\
$(2,1)$       & $0.48447$  & $0.49004$  & $0.48141$  & $0.48239$  & $0.48225$ \\
$(2+i,1)$     & $0.24805$  & $0.24859$  & $0.24886$  & $0.24782$  & $0.24711$ \\
$(2+i,1+i)$   & $0.24349$  & $0.24449$  & $0.24406$  & $0.24317$  & $0.24254$ \\
$(3,1+i)$     & $0.04253$  & $0.04104$  & $0.04209$  & $0.04209$  & $0.04227$ \\
\bottomrule
\end{tabular}
\caption{$\OK=\Z[i]$, $n=3$: exact values of $X^{-6}\#\{F\in\Fc_3(X):F(u)=1\}$ compared with
$\nu_K(u)=\pi^4\abs{u_1}^{-6}\gamma_K(\abs{u_2}/\abs{u_1})$ (Lemma~\ref{lem:slice}).}
\label{tab:slices}
\end{table}

\subsection{Cubic Thue equations over \texorpdfstring{$\Z$}{Z} of small height}
For $K=\Q$, $n=3$ and $h=1$ we determined, for each irreducible cubic form $F\in\Z[x,y]$ of height at
most~$25$, whether the equation $F(x,y)=1$ is everywhere locally soluble (by
Proposition~\ref{prop:cubic}), and whether it has a solution with $\abs y\leq10^{30}$.

We first searched for solutions in a fixed finite region by direct enumeration. Then we treated completely,
up to $\abs y\leq10^{30}$, every locally soluble form without a solution in this region, as follows. Let
$\theta_1,\theta_2,\theta_3$ be the roots of $f(t)=F(t,1)$. A solution with $\abs y$ larger than an
explicit bound $Y_L(F)$, depending on the numbers $\abs{f'(\theta_i)}$ and $\abs{\mathrm{Im}\,\theta_i}$,
gives a convergent $x/y$ of the continued fraction of a real root (Legendre's criterion). For all our forms
we found $Y_L(F)\leq10^4$.

For the forms with at least four solutions in the region, we recomputed the number of solutions in the same
way. For the other forms, Table~\ref{tab:Zdata} uses the number of solutions in the region. Hence the
column $XS/N$ of Table~\ref{tab:Zdata} is a lower bound.

By Theorem~\ref{thm:B}, $X$ times the average number of solutions of size at most $Y(X)$, over all forms
of height at most~$X$, tends to $C_{3,\Q}$ as $X\to\infty$. Theorem~\ref{thm:B} and
Conjecture~\ref{conj:refined} concern all forms. For the irreducible forms of Table~\ref{tab:Zdata} we
expect the same limits, since the proportion of reducible forms tends to~$0$. Thus, if
Conjecture~\ref{conj:refined} holds and the forms with several solutions are rare, the columns $XG/N$,
$XS/N$ and $XG/L$ should tend to $C_{3,\Q}$, $C_{3,\Q}$ and $C_{3,\Q}/\rho_\Q(1)=6.56$.

In Table~\ref{tab:Zdata}, the column $XS/N$ lies between $4.70$ and $4.78$ already for small heights, while
the two other columns increase slowly. The difference between $XS/N$ and $XG/N$ comes from the forms with
several solutions; for $X=25$, these forms are $2.16\%$ of all forms.

\begin{table}[ht]
\centering\small
\begin{tabular}{@{}rrrrr@{}}
\toprule
$X$ & $N$ & $XG/N$ & $XS/N$ & $XG/L$ \\
\midrule
$10$ & $158\,984$    & $3.428$ & $4.704$ & $4.507$ \\
$15$ & $803\,912$    & $3.794$ & $4.776$ & $5.061$ \\
$20$ & $2\,540\,384$ & $3.974$ & $4.759$ & $5.255$ \\
$25$ & $6\,205\,816$ & $4.108$ & $4.766$ & $5.520$ \\
\bottomrule
\end{tabular}
\caption{Irreducible cubic forms $F\in\Z[x,y]$ of height at most~$X$ and the equation $F(x,y)=1$: $N$ is
the number of forms, $L$ the number of everywhere locally soluble equations, $G$ the number of equations
with a solution satisfying $\abs y\leq10^{30}$, and $S$ the total number of solutions found.
Conjecturally the last three columns tend to $4.7675$, $4.7675$ and~$6.56$; the column $XS/N$ is a lower
bound (see the text).}
\label{tab:Zdata}
\end{table}

\subsection{Checks of the lemmas}
We also tested numerically Lemmas~\ref{lem:lattice}, \ref{lem:congruence} and~\ref{lem:roots}, and the
bounds~(ii) and~(iii) in the proof of Lemma~\ref{lem:rho}: over~$\Z$ and~$\Z[i]$ on random examples, and by
exhaustive enumeration over small finite fields. We found no exception.

\section*{Declaration on the use of AI}
A first version of the proofs and the computations of
Section~\ref{sec:numerics} were corrected with the assistance of the AI system Claude (Anthropic), which was
also used for the later revisions of the text.

\bigskip
{\footnotesize
\noindent\textsc{B. Faye, UFR SAT, Universit\'e Alioune Diop, Bambey, 30, S\'en\'egal}\\
\textit{Email address:} \texttt{bernadette.faye@uadb.edu.sn}\par}

\end{document}